\documentclass[11pt,letterpaper,oneside,reqno]{amsart}
\usepackage[T1]{fontenc}
\usepackage{lmodern,microtype,amssymb,mathtools}
\usepackage[letterpaper,hmargin=0.99in,vmargin=0.86in,headheight=15pt]{geometry}
\usepackage{xcolor,booktabs}
\definecolor{ink}{HTML}{154E65}
\usepackage[colorlinks=true,allcolors=ink,pdftitle={Tor-persistence and the monotonicity of Betti numbers},pdfauthor={Justin Lyle}]{hyperref}
\newcommand{\pd}{\operatorname{pd}}
\newcommand{\Tor}{\operatorname{Tor}}
\newcommand{\rank}{\operatorname{rank}}
\newcommand{\Ext}{\operatorname{Ext}}
\newcommand{\RHom}{\mathbf R\!\operatorname{Hom}}
\newcommand{\CI}{\operatorname{CI-dim}}

\newcommand{\im}{\operatorname{im}}
\newcommand{\Z}{\mathbb Z}
\newcommand{\cok}{\operatorname{coker}}
\newcommand{\soc}{\operatorname{soc}}
\newcommand{\step}[1]{\par\smallskip\noindent\textit{#1.}\enspace}
\newtheorem{mainthm}{Theorem}

\newtheorem{maincor}[mainthm]{Corollary}
\newtheorem{thm}{Theorem}[section]
\newtheorem{prop}[thm]{Proposition}
\newtheorem{lem}[thm]{Lemma}
\newtheorem{cor}[thm]{Corollary}
\theoremstyle{remark}
\newtheorem{rem}[thm]{Remark}
\newtheorem{ex}[thm]{Example}
\numberwithin{equation}{section}
\newcommand{\edim}{\operatorname{edim}}
\newcommand{\dep}{\operatorname{depth}}
\newcommand{\fm}{\mathfrak m}
\newcommand{\HH}{\mathrm H}
\newcommand{\TateH}{\widehat{\mathrm H}}
\newcommand{\Ten}{\otimes_R}
\newcommand{\Lot}{\otimes_R^{\mathbf L}}
\newcommand{\TC}{\mathcal T}
\newcommand{\be}{\beta}
\newcommand{\dt}{d_{\mathrm{T}}}
\newcommand{\kk}{\otimes_k}
\newcommand{\dd}{\partial}
\newcommand{\La}{\bigwedge}
\newcommand{\Hom}{\operatorname{Hom}}

\newcommand{\End}{\operatorname{End}}
\newcommand{\V}[1]{V_{\overline{#1}}}
\newcommand{\U}{\mathcal U}
\newcommand{\Cols}{\mathcal C}
\newcommand{\Aux}{\mathcal B}
\newcommand{\ii}{\mathrm i}
\newcommand{\w}{\omega}
\allowdisplaybreaks[1]
\title{Tor-persistence and the monotonicity of Betti numbers}
\author[Lyle]{Justin Lyle}
\email[Justin Lyle]{jll0107@auburn.edu}
\urladdr{https://jlyle42.github.io/justinlyle/}
\address{Department of Mathematics and Statistics \\ 305 W Samford Avenue \\
Auburn University, AL 36849}
\date{}
\begin{document}
\raggedbottom

\begin{abstract}
Let $(R,\mathfrak{m},k)$ be a commutative Noetherian local ring and let $M$
be a finitely generated $R$-module. When $\operatorname{char} k=p>0$
and $M$ has infinite projective dimension, we prove that the $p$-fold
derived tensor power of $M$ has unbounded homology and give an explicit
bound on the gaps between its nonzero homology groups. As a consequence,
we show that every local ring of residue characteristic two is
Tor-persistent, which in particular verifies the longstanding Tachikawa conjecture in this setting. On the other hand, over every field $k$ of characteristic different
from two, we construct a Tor-persistent standard graded Artinian
Gorenstein $k$-algebra $H$ for which $R:=H[y]/(y^2)$ is not
Tor-persistent. In fact, $R$ admits an indecomposable graded
$R$-module $M$ with a linear resolution of period one for which $\operatorname{Tor}_i^R(M,M)=0$ for all $i>0$. As $R$ is itself
a quotient of a Tor-persistent local ring by a regular element, these
examples resolve open questions of \c{S}ega and of Avramov, Iyengar,
Nasseh, and Sather-Wagstaff in the negative. The construction of $H$ also allows us to resolve longstanding
questions of Ramras and Avramov on the eventual behavior of Betti
numbers. Indeed, over every field, including those of characteristic
two, we show that $H$ admits an indecomposable graded module $N$ with
a linear periodic resolution whose Betti sequence has least period
four. By taking tensor powers of $N$ over $k$, we obtain indecomposable
modules of every finite complexity greater than one whose Betti numbers
tend to infinity but decrease by arbitrarily large amounts.
\end{abstract}
\maketitle

\section{Introduction}

Let $(R,\fm,k)$ be a commutative Noetherian local ring and let $M$
and $N$ be finitely generated $R$-modules. The vanishing of
$\Tor_{i \gg 0}^R(M,N)$ is often philosophized as an intersection
condition on the geometry of $M$ and $N$. When $R$ is a complete
intersection, this intuition can be made precise through the cohomological support theory of Avramov and Buchweitz \cite{AB}.
Indeed, we have $\Tor_{i \gg 0}^R(M,N)=0$ if and only if the
cohomological supports of $M$ and $N$ have no common point away
from the origin. Taking $M=N$, we see that $\Tor_{i \gg 0}^R(M,M)=0$ if and only if $\pd_R(M)<\infty$.

Motivated in part by this observation, Avramov, Iyengar, Nasseh,
and Sather-Wagstaff \cite{AINSW} define $R$ to be \emph{Tor-persistent}
if, for every finitely generated $R$-module $M$, we have
\[
       \Tor_{i \gg 0}^R(M,M)=0
         \quad\Longrightarrow\quad \pd_R(M)<\infty,
\]
and they ask whether every commutative Noetherian ring is
Tor-persistent. This question was also motivated by work of
\c{S}ega \cite[p.~1266]{Sega}, who had previously noted that no
examples of rings which are not Tor-persistent were known.
Outside the complete intersection case, several
other classes of rings were shown to be Tor-persistent in
\cite{AINSW}, including Golod rings, rings of small
embedding codepth or multiplicity, and rings sufficiently close
to a complete intersection via linkage. Lyle, Monta\~no, and
Sather-Wagstaff \cite{LMSW} also showed that every local ring with
$\fm^3=0$ is Tor-persistent and made some observations in the graded
setting on the impact of Tor-persistence on Hilbert series.

In this work, we give an affirmative answer to this question for
local rings of residue characteristic two and construct counterexamples
over every field of characteristic different from two. 

The affirmative result is
a special case of a more general statement about derived tensor
powers. To state this result, we set
$M^{[r]}:=M\Lot\cdots\Lot M$ with $r \ge 1$ factors, so that
$\HH_i(M^{[2]})=\Tor_i^R(M,M)$. We let $e:=\edim(R)$ be the embedding dimension of $R$,
$c:=e-\dep(R)$ be its embedding codepth, and we set $\rho:=e+c$.
\begin{mainthm}\label{thm:positive}
Suppose $\operatorname{char}(k)=p>0$ and let $n\ge0$. If $\pd_R(M)\ge n$, then we have
\[
  \HH_i(M^{[p]})\ne0
  \quad\text{for some}\quad
        \max\{0,pn-\rho\}\le i\le pn .
\]
\end{mainthm}

Theorem~\ref{thm:positive} is a consequence of a more general result
on Tate homology (see Theorem~\ref{thm:tate}), the proof of which was
inspired by recent work of VandeBogert \cite{VB}. Note that the lower
bound in Theorem~\ref{thm:positive} is sharp even when $R$ is regular.
Indeed, taking $M=k$ and $n=e$ and resolving $p-1$ copies of $k$ by
the Koszul complex, we see that $(p-1)e=pn-\rho$ is the largest $i$
for which $\HH_i(k^{[p]})\ne0$.

Taking $p=2$ in Theorem~\ref{thm:positive} immediately gives the following.

\begin{maincor}\label{cor:two}
Every commutative Noetherian local ring with $\operatorname{char}(k)=2$ is Tor-persistent. In fact, if $\pd_R(M)=\infty$, then for each
$n\ge0$ we have $\Tor_i^R(M,M)\ne0$ for some
$\max\{0,2n-\rho\}\le i\le 2n$.
\end{maincor}

Another consequence concerns the commutative case of a
longstanding conjecture of Tachikawa in the representation theory of
Artin algebras. Namely, given a Cohen--Macaulay local ring $R$ with
canonical module $\w_R$, the conjecture asks whether $R$ is Gorenstein
whenever $\Ext_R^i(\w_R,R)=0$ for all $i>0$. The connection with
Tor-persistence is perhaps most transparent when $R$ is Artinian,
as in this case Matlis duality gives
\[
       \Ext_R^i(\w_R,R)\cong
           \Hom_R\big(\Tor_i^R(\w_R,\w_R),\w_R\big).
\]

Avramov, Buchweitz, and \c{S}ega \cite[Introduction]{ABS} conjectured
that one can dispense with the Cohen--Macaulay hypothesis by replacing
$\w_R$ with a normalized dualizing complex $D_R$. When
$\operatorname{char}(k)=2$, we prove the following stronger version
of their conjecture.

\begin{maincor}\label{cor:tachikawa}
Suppose $\operatorname{char}(k)=2$ and $R$ admits a dualizing complex
$D_R$. If $\Ext_R^i(D_R,R)=0$ for $i\gg0$, then $R$ is Gorenstein.
\end{maincor}

In fact, when $R$ is not Gorenstein, we give explicit intervals in
which some $\Ext_R^i(D_R,R)$ must be nonzero (see
Corollary~\ref{cor:dualizing}).

For the negative result, Avramov, Iyengar,
Nasseh, and Sather-Wagstaff \cite[Proposition~1.4]{AINSW} showed that
if $R$ admits a Tor-persistent quotient by a regular sequence, then
$R$ itself is Tor-persistent, and they ask in \cite[Section~2]{AINSW}
whether the converse holds. Our examples allow
us to answer this question in the negative as well, even when the
regular sequence consists of a single element.

\begin{samepage}
\begin{mainthm}\label{thm:negative}
Let $k$ be a field of characteristic different from two. There
exists a Tor-persistent standard graded Artinian Gorenstein
$k$-algebra $H$ such that
\[
                        R:=H[y]/(y^2)
\]
is not Tor-persistent. In fact, there is a family
$(M_\lambda)_{\lambda\in k}$ of indecomposable finitely generated
graded $R$-modules with linear resolutions of period one such that, for all $\lambda,\mu\in k$ and each
$i>0$, we have
\[
  \Tor_i^R(M_\lambda,M_\mu)=0
       \quad\Longleftrightarrow\quad \lambda+\mu\ne0 .
\]
\end{mainthm}
\end{samepage}

In particular, if $\lambda\ne0$, then we have $\pd_R(M_\lambda)=\infty$
by periodicity, whereas $\Tor_i^R(M_\lambda,M_\lambda)=0$ for
all $i>0$ since $2\lambda\ne0$.

Setting $Q:=H[y]_{(H_+,y)}$, then since $Q/(y)\cong H$ is Tor-persistent,
so is $Q$, whereas $Q/(y^2)\cong R$ is not. Thus, while
Tor-persistence passes to the quotient by a regular element outside
the square of the maximal ideal \cite[Propositions~1.5 and~3.8(1)]{AINSW},
it need not pass to the quotient by the square of the very same element.

In light of Theorem~\ref{thm:positive}, it is natural to ask how
many copies of $M_\lambda$, with $\lambda\ne0$, one must tensor
together before the resulting derived tensor product has unbounded
homology. When $\operatorname{char}(k)=p>2$, we know from
Theorem~\ref{thm:positive} that $p$ copies suffice. It turns out
that three copies always suffice, even in characteristic zero.
In fact, we show in Proposition~\ref{prop:higher} that, for each
$r\ge3$ and every $i>0$, we have
\[
                   \HH_i(M_\lambda^{[r]})_i\ne0,
\]
where the last subscript denotes internal degree.

Our examples $M_\lambda$ even have finite complete intersection dimension, which implies that even when $\Tor^R_{i>0}(M,M)=0$, finiteness of complete intersection dimension need not pass from a module to its tensor square.

\begin{maincor}\label{cor:ci}
Let $M:=M_\lambda$ with $\lambda\ne0$ in the family constructed
in the proof of Theorem~\ref{thm:negative}. With $Q:=H[y]_{(H_+,y)}$, we have $R\cong Q/(y^2)$ and
\[
       \pd_Q(M)=1,\qquad \CI_R(M)=0,\quad\text{and}\quad
       \CI_R(M\Ten M)=\infty .
\]
\end{maincor}

In the other direction, a recent result of Jorge-P\'erez, Kimura,
Mendoza-Rubio, and Nascimento \cite[Theorem~1.6]{JKMN} implies that
if $M$ and $N$ are nonzero and $\Tor_i^R(M,N)=0$ for all $i>0$,
then finiteness of complete intersection dimension passes from
$M\Ten N$ to both factors.

\subsection*{The growth of Betti numbers}
The algebra $H$ itself allows us to resolve
a seemingly unrelated and longstanding question of Avramov
\cite[p.~34]{Av84}, who asked whether the Betti numbers of a
finitely generated module over a local ring are eventually
nondecreasing. In the case of bounded Betti numbers, this amounts
to an earlier question of Ramras \cite{Ramras}, who asked whether
a bounded sequence of Betti numbers must be eventually constant
(see also \cite[Problems~4.3.2 and~4.3.3]{Av98}).

As a periodic sequence which is eventually constant is constant,
one way to answer both questions in the negative would be to give
an affirmative answer to a question of McCullough and Peeva
\cite[Problem~4.16]{MP}, who asked whether there exists a periodic
module with nonconstant Betti numbers. We show that such modules
exist over every field.

\begin{mainthm}\label{thm:betti}
Over any field $k$, there exists a Tor-persistent standard graded
Artinian Gorenstein $k$-algebra $H$ admitting a finitely generated
indecomposable graded $H$-module $N$ with a linear resolution of period four whose Betti sequence also has least period four.
\end{mainthm}

In fact, the Betti sequence of $N$ is obtained by indefinitely
repeating the four terms
\[
                         a-b,\quad a,\quad a+b,\quad a
\]
with $a>b>0$.
The connection with Theorem~\ref{thm:negative} is perhaps somewhat
surprising, as each of the modules $M_\lambda$ appearing there has
constant Betti numbers. Indeed, when $\operatorname{char}(k)\ne2$,
we use the same algebra $H$ in both theorems, and upon setting
$y=0$ in the minimal free resolution of $M_1$, we obtain a minimal
free resolution over $H$ which decomposes as a direct sum of four
periodic resolutions whose Betti sequences are precisely the four
translates of the Betti sequence of $N$. In particular, for each
$i\ge0$ we have
\[
       \be_i^R(M_1)=\be_i^H(N)+\be_{i+1}^H(N)
                     +\be_{i+2}^H(N)+\be_{i+3}^H(N).
\]

In light of Theorem~\ref{thm:betti}, one might still ask whether
Avramov's question has an affirmative answer when the Betti numbers
tend to infinity. But by taking tensor powers of the
module $N$ over the ground field, we obtain examples in which even
the decreases between consecutive Betti numbers are unbounded.

Recall that the complexity of a module $M$ is the least nonnegative
integer $s$ such that $\be^R_i(M)=O(i^{s-1})$, or infinity if no such
integer exists.

\begin{maincor}\label{cor:drops}
Let $k$ be a field and let $s\ge2$ be an integer. There exist a standard graded
Artinian Gorenstein $k$-algebra $B$ and a finitely generated indecomposable graded
$B$-module $T$ of complexity $s$ with a linear resolution such that
\[
     \lim_{i\to\infty}\be_i^B(T)=\infty
     \qquad\text{and}\qquad
     \liminf_{i\to\infty}\big(\be_{i+1}^B(T)-\be_i^B(T)\big)=-\infty .
\]
The sequence $\be_i^B(T)/i^{s-1}$ has exactly three distinct
subsequential limits, all positive, and the ratios of consecutive
Betti numbers do not converge. 
\end{maincor}

\begin{samepage}
Taken together, Theorem~\ref{thm:betti} and Corollary~\ref{cor:drops}
also give negative answers to two further questions of Avramov
\cite[Problems~4.3.5 and~4.3.6]{Av98}. Indeed, for each integer
$s\ge1$, we obtain a module $M$ of complexity $s$ for which neither
of the sequences
\[
              \frac{\be_i^R(M)}{i^{s-1}}
       \qquad\text{and}\qquad
              \frac{\be_{i+1}^R(M)}{\be_i^R(M)}
\]
converges. In connection with the latter, we note that Kimura
\cite[Theorem~2.2]{Kimura} recently established uniform positive lower
and finite upper bounds over a fixed local ring for the ratios of
consecutive Betti numbers of modules of infinite projective dimension
in sufficiently large degrees, and that for every such module the
$i$th roots of its Betti numbers converge to its curvature by \cite{Bass}.
\end{samepage}

It is worth comparing Corollary~\ref{cor:drops} with a result of
Avramov, Gasharov, and Peeva \cite[Theorem~8.1 and Corollary~8.2]{AGP},
who showed that if $M$ has finite complete intersection dimension and
complexity $s\ge2$, then the differences
\[
                         \be_{i+1}^R(M)-\be_i^R(M)
\]
are eventually positive and of order $i^{s-2}$. For the modules in
Corollary~\ref{cor:drops}, we show in Section~\ref{sec:unbounded}
that these differences are eventually negative on two residue classes
modulo four and positive on the other two. Moreover, both the increases
and the decreases are of order $i^{s-1}$, the same order as the Betti
numbers themselves.

\subsection*{Outline of the proof of Theorem~\ref{thm:positive}}
Let $F$ be a minimal free resolution of $M$ and set
$X:=F^{\otimes_R p}$. Since $\pd_R(M)\ge n$, we may choose a basis
element $v\in F_n$. If $v^{\otimes p}$ were a cycle in $X$, then,
by minimality, it could not be a boundary, and we would have
$\HH_{pn}(M^{[p]})\ne0$. As we saw immediately following
Theorem~\ref{thm:positive}, however, this homology group can vanish
even when $R$ is regular.

The idea is to lift $v^{\otimes p}$ to a cycle in a larger complex
while controlling how far the tensor degree can drop in the process.
Motivated by the work of VandeBogert \cite{VB} on tensor squares,
we consider the action of the cyclic group of order $p$ on $X$ and
make use of the associated Tate complex. Writing $\gamma$ for the
cyclic permutation of the factors with the usual signs, the Tate
differential alternates, up to sign, between the maps
\[
                1-\gamma
       \qquad\text{and}\qquad
                1+\gamma+\cdots+\gamma^{p-1}.
\]
Modulo $\fm$, both maps annihilate $v^{\otimes p}$ since $\gamma$
fixes $v^{\otimes p}$ and $\operatorname{char}(k)=p$. Moreover, no
other basis tensor can be carried to $v^{\otimes p}$ by a cyclic
permutation. As the differential of $F$ vanishes modulo $\fm$, it
follows that the coefficient of $v^{\otimes p}$ modulo $\fm$ is
unchanged upon subtracting a boundary.

To construct the desired lift, we take $K$ to be the Koszul complex
on a minimal generating set of $\fm$, so that each entry of the
differential of $F$ is a boundary in $K$. The main technical
ingredient of the proof, established in Section~\ref{sec:diagonal},
is that we can lift $v^{\otimes p}$ to a Tate cycle on $K\Ten X$
such that, for each term of tensor degree $i$ and Koszul degree $s$,
we have
\[
                         i+2s\ge pn.
\]
To see the significance of this bound, observe that if $i+s<pn-c$,
then we must have $s>c$, and hence $\HH_s(K)=0$. In
Section~\ref{sec:detect} we use this vanishing to remove all such
terms by subtracting boundaries. Since $s\le e$, each
remaining term has tensor degree at least $pn-c-e=pn-\rho$.

Among all representatives of the resulting homology class, choose
one whose least tensor degree $i$ is as large as possible. Since
the coefficient of $v^{\otimes p}$ remains one modulo $\fm$, we have
\[
                         pn-\rho\le i\le pn.
\]
The component of tensor degree $i$ is necessarily a cycle for the
tensor differential. If we had $\HH_i(M^{[p]})=0$, we could remove
this component by subtracting a boundary without introducing terms
of lower tensor degree, contradicting our choice of $i$.

\subsection*{The construction in Theorems~\ref{thm:negative} and~\ref{thm:betti}}
Theorem~\ref{thm:negative} grew out of ongoing joint work on a support
theory for derived complete intersections, and in this setting there is a simple example which explains the role of the characteristic. Let $k$ be a field
of characteristic different from two and consider the exterior
differential graded algebra
\[
 E:=\La_k(\alpha,\beta),\qquad
 |\alpha|=1,\quad |\beta|=3,\quad\text{with}\quad \dd_E=0.
\]
Since $E$ is its own minimal model over $k$, it is a derived
complete intersection in the sense of Brown and Lyle \cite{BL}.
Its ring of cohomology operators is $\Ext_E^*(k,k)=k[u,v]$, where
$u$ and $v$ have cohomological degrees two and four, respectively.

For the modules considered in Section~\ref{sec:dg}, boundedness
of Tor over $E$ is detected by setting the sum of the two actions
of each operator equal to zero. Identifying one action with the
negative of the other gives the \emph{antipode} $(u,v)\mapsto(-u,-v)$.
Over an ordinary complete intersection the operators all have
degree two, so negation preserves every homogeneous cone, a fact
we take advantage of in Proposition~\ref{prop:cisquare}. Over $E$,
however, $v$ and $u^2$ have the same degree, and the antipode
negates $v$ while fixing $u^2$.

In particular, the parabola $C_\lambda$ defined by $v=\lambda u^2$
is homogeneous, and the antipode carries $C_\lambda$ to $C_{-\lambda}$.
Viewing these curves as subsets of $\bar k^2$, we have
\[
 C_\lambda\cap(-C_\mu)=\{0\}
       \quad\Longleftrightarrow\quad \lambda+\mu\ne0.
\]
We thus recover precisely the condition appearing in
Theorem~\ref{thm:negative}. The point is that, when $\lambda\ne0$,
the parabola $C_\lambda$ meets its own image under the antipode
only at the origin.

In Section~\ref{sec:dg} we realize each $C_\lambda$ as the support
of a differential graded $E$-module $P_\lambda$ with finite-dimensional
homology by imposing the equation of the parabola directly on a
resolution of $k$. We show that a derived tensor product of these
modules has unbounded homology precisely when one can choose points
on the corresponding parabolas, one on each and not all zero, whose
sum is zero. For the tensor square, this amounts to asking whether one of
the parabolas meets the image of the other under the antipode away
from the origin. For three or more factors, however, we are asking
for a nontrivial solution over $\bar k$ to two homogeneous equations
in at least three unknowns, and such a solution always exists. Thus
we already see in this simple example why tensoring three copies suffices.

The difficulty is to translate this behavior to an ordinary local ring,
whose homological behavior is not so rigidly captured by cohomological
supports. The idea is to realize the two exterior generators of $E$
as Koszul cycles. Indeed, over $R=H[y]/(y^2)$, the relation $y^2=0$
supplies the one-cycle $ye_y$. To realize the other generator, we
seek a three-cycle $b$ with linear coefficients in a Koszul complex
$K$ on linear forms over $H$.

To see what we should ask of $b$, let $M_\lambda$ be the underlying
free $H$-module of $K$ with $y$ acting by
\[
                    D_\lambda:=\dd+\lambda b\wedge(-).
\]
Since $b$ is a cycle of odd degree, we have $D_\lambda^2=0$. The key
observation is that, in testing for the vanishing of Tor, we may
identify the two sets of Koszul generators arising from the two
modules. The contributions of $\lambda b$ and $\mu b$ then add,
so that for each $i>0$ we have
\[
    \Tor_i^R(M_\lambda,M_\mu)=0
       \quad\Longleftrightarrow\quad \HH(K,D_{\lambda+\mu})=0.
\]
When $\mu=-\lambda$, we recover the ordinary Koszul differential,
which has nonzero homology in degree zero. For every other choice
of $\mu$, a change of basis reduces exactness to that of $D_1$.
Thus the antipode reappears in the cancellation of the two three-cycles.

It is worth pointing out that the choice of degrees which allowed
us to consider the parabola in the first place also accounts for
the period four in Theorem~\ref{thm:betti}. Indeed, the two summands
of $D_1$ change exterior degree by $-1$ and $3$, respectively.
Consequently, as soon as we can arrange for $D_1$ to be exact,
grouping the exterior powers by degree modulo four gives a
four-periodic linear resolution. Moreover, there is no restriction
on the characteristic in this observation.

Much of the remainder of the paper is devoted to constructing an
algebra and a three-cycle $b$ for which $D_1$ is exact. In
Example~\ref{ex:triple} we give a small example involving only
three exterior generators in which the desired vanishing criterion
already holds on the linear strand of Tor. Although the remaining
strand never vanishes, this example turns out to be the starting
point for our construction.

Indeed, by grouping the exterior generators into triples and
essentially repeating this example, we arrange in Section~\ref{linear}
that cohomology can occur only in the highest coefficient degree.
It is then natural to try to kill the remaining cohomology by
adjoining generators one degree earlier and prescribing their
products with linear forms. The difficulty is that adjoining even
a single generator contributes an entire copy of the exterior
algebra to the complex. Thus we must simultaneously supply preimages
for all of the remaining cohomology classes without introducing any
new ones.

As our ultimate goal is to obtain a connected graded algebra, the summand supplying its unit can occur only once. We may, however, take arbitrarily many copies of modules generated in positive degrees without enlarging the degree-zero component. By first working with modules, we can thus adjust the Hilbert series before prescribing the products. In Section~\ref{linear} we exploit this freedom to arrange that four relevant connecting maps are square. The difficulty is that the same products determine all four maps simultaneously, so that we cannot prescribe them independently.

The idea is to adjoin sufficiently many copies of an auxiliary module generated in positive degrees and first map onto the cohomology of these auxiliary summands. It then suffices to map the kernel isomorphically onto the remaining cohomology. The advantage of doing so is that, by controlling how this kernel is embedded in the source, we can arrange that the restriction of the remaining map to the kernel may be prescribed arbitrarily in each of the four residue classes.

In constructing the auxiliary module, we pair certain tensor products
with their shifted truncations. In Section~\ref{count} we show that
augmenting the last tensor factor gives a short exact sequence
which allows us, for the purpose of a dimension estimate, to replace
each shifted truncation by a direct sum of modules involving fewer
triples. The symmetries of the resulting cokernels then allow us to
reduce the estimate to a count by exterior degree. This gives a
strict dimension inequality
which we use twice in Section~\ref{completion}, first to obtain an
invertible matrix and then to prescribe the map on the kernel.
Finally, in Section~\ref{general} we realize the prescribed products
in a standard graded algebra.

The resulting algebra is Artinian and level. In Section~\ref{lift}
we show how to pass from this algebra to a Gorenstein algebra $H$
by two idealizations while preserving the exactness of $D_1$.
The freedom to choose the number of generators in the first
idealization allows us to force every unbounded sequence of Betti
numbers over $H$ to grow too rapidly for positive self-Tor to vanish.
In this way, we ensure that $H$ itself is Tor-persistent.

With $n=60$ as in Section~\ref{lift}, the matrices $\Psi_\lambda$
in \eqref{eq:matrix} have size $2^{60}\times2^{60}$. The sum of the
Betti numbers over one period is also $2^{60}$ in
Theorem~\ref{thm:betti}. Moreover, in Section~\ref{completion}
we obtain the auxiliary invertible matrix by a general position
argument. Thus, while the construction is effective in principle,
we do not give an explicit presentation of a particular algebra $H$.
It would be interesting to find examples small enough to admit
direct computation.

\section{Detecting homology by the cyclic action}\label{sec:detect}
In Sections~\ref{sec:detect} and~\ref{sec:diagonal} we assume that
$\operatorname{char}(k)=p>0$ unless otherwise specified. We index complexes homologically and
use the Koszul sign rule for permutations and tensor products of
graded maps.

\subsection{The cyclic complex}\label{sec:cyclic}
Let $G:=C_p=\langle\gamma\rangle$ and set $N_G:=\sum_{a=0}^{p-1}\gamma^a$.
Given a homogeneous basis, we call a basis tensor
$x_1\otimes\cdots\otimes x_p$ \emph{diagonal} if $x_1=\cdots=x_p$,
and \emph{off-diagonal} otherwise. In a $p$-fold tensor power over
$k$, each diagonal basis tensor spans a trivial $k[G]$-module under
signed rotation, whereas the orbit of each off-diagonal basis
tensor spans a free $k[G]$-module since $p$ is prime. Thus alternating
$1-\gamma$ and $N_G$ gives an exact complex on each free orbit,
while both maps vanish on the diagonal basis tensors.

To use the same construction over $R$, we let $P$ denote the
complex with $P_j=\Z[G]$ for each $j\in\Z$
and differential $1-\gamma^{-1}$ for $j$ odd and $N_G$ for $j$ even.
For a complex $Y$ with a $G$-action we set
\[
    \TC(Y):=(Y\otimes_{\Z}P)_G,
\]
where we take coinvariants for the diagonal action and direct sums
along total degrees.

Since $P_j=\Z[G]$ for each $j\in\Z$, we may view $\TC(Y)$ as the
totalization of a double complex having a copy of $Y$ in each column.
We refer to the column index $j$ as the \emph{Tate index}. The copy
of $Y_q$ in bidegree $(q,j)$ has total degree $q+j$. The differential
is $d_Y+\dt$, where $d_Y$ preserves the Tate index and $\dt$ lowers
it by one. More precisely, on the row of ordinary degree $q$, the
Tate differential is $(-1)^q$ times the indicated maps
\[
 \cdots\longrightarrow\underset{j=2}{Y}\xrightarrow{\ N_G\ }
 \underset{j=1}{Y}\xrightarrow{\ 1-\gamma\ }\underset{j=0}{Y}
 \xrightarrow{\ N_G\ }\underset{j=-1}{Y}\longrightarrow\cdots .
\]
For each $j\in\Z$, we set
\[
 \delta_j:=
 \begin{cases}
  1-\gamma & j\text{ odd},\\
  N_G & j\text{ even},
 \end{cases}
\]
so that the restriction of $\dt$ to the summand of bidegree $(q,j)$
is $(-1)^q\delta_j$.
For a module $V$ concentrated in degree zero we write
$\TateH_j(G,V):=\HH_j(\TC(V))$. In particular, we have
\[
  \TateH_0(G,V)=\ker(N_G)/(1-\gamma)V\quad\text{and}\quad
  \TateH_1(G,V)=V^G/N_G V.
\]
When $p=2$ and $2=0$ in the coefficient ring, identifying the
columns gives the differential $d_Y+1+\gamma$ on $\bigoplus_q Y_q$.

By considering all diagonal basis tensors of a given degree at once,
we obtain a bound in terms of Betti numbers. To state it, fix a minimal Cohen presentation
$Q_0\twoheadrightarrow\widehat R$, so that
$Q_0$ is regular local of dimension $e$. For a finitely generated
$R$-module $L$ we write $\be_s^{Q_0}(L):=\dim_k\Tor_s^{Q_0}(k,\widehat L)$ for the $s$th Betti number.

\begin{samepage}
\begin{thm}\label{thm:tate}
Let $F$ be a nonnegative minimal complex of finitely generated free $R$-modules and
let $G$ act on $X:=F^{\otimes_R p}$ by cyclically permuting the factors
with the usual signs. Set $T_{i,j}:=\TateH_j(G,\HH_i(X))$. For each
$n\ge0$ we have
\[
 \rank_R(F_n)\le \sum_{i\in I_n}\sum_{s=0}^e\be_s^{Q_0}(T_{i,n+1-i-s}) \qquad \text{and}
 \qquad I_n:=\{i\ge0\mid pn-\rho\le i\le pn\}.
\]
In particular, if $F_n\ne0$, then we have $T_{i,j}\ne0$ for some $i\in I_n$
and $j\in\{0,1\}$.
\end{thm}
\end{samepage}

The key to the proof of Theorem~\ref{thm:tate} is to lift each
diagonal basis tensor to a cycle while controlling how far the tensor
degree drops in the process. We formulate the requisite lifting
result in Proposition~\ref{prop:lift} and use it in
Section~\ref{sec:removal} to establish Theorem~\ref{thm:tate}.

To this end, fix a homogeneous basis of $F$.
Explicitly, the action of $G$ on $X$ is given on homogeneous elements by
\[
 \gamma(x_1\otimes\cdots\otimes x_p)
 =(-1)^{|x_p|(|x_1|+\cdots+|x_{p-1}|)}
 x_p\otimes x_1\otimes\cdots\otimes x_{p-1}.
\]
By minimality, for each homogeneous basis element $y$ of $F$, we have
\[
                  d_X(y^{\otimes p})\in\fm X_{p|y|-1}.
\]
Thus, if $K$ is the Koszul complex on a minimal generating set of
$\fm$, each coefficient of $d_X(y^{\otimes p})$ belongs to $d_K(K_1)$.
We give $K$ the trivial $G$-action, so that the augmentation $K\to k$
induces a morphism of complexes
\[
                 \TC(K\Ten X)\longrightarrow\TC(k\Ten X).
\]

For each homogeneous basis element $y$ of $F$, we have
\[
             \gamma(y^{\otimes p})=(-1)^{(p-1)|y|}y^{\otimes p}.
\]
Consequently, whenever $j\equiv1+(p-1)|y|\pmod 2$, we have
\begin{equation}\label{eq:parity}
       \delta_j(y^{\otimes p})=0
       \qquad\text{and}\qquad
       \delta_{j+1}(y^{\otimes p})=p\,y^{\otimes p}.
\end{equation}

Fix $n\ge0$ and take $j_*\in\{0,1\}$ such that
$j_*\equiv1+(p-1)n\pmod 2$.

\begin{lem}\label{lem:functional}
Let $v\in F_n$ be a basis element and let
\[
                \lambda_v\colon (k\Ten X)_{pn}\longrightarrow k
\]
be the coordinate functional corresponding to $v^{\otimes p}$.
The composite
\[
 \TC(k\Ten X)_{pn+j_*}
 \xrightarrow{\ \pi_{pn,j_*}\ }(k\Ten X)_{pn}
 \xrightarrow{\ \lambda_v\ }k,
\]
where $\pi_{pn,j_*}$ denotes projection onto the summand of bidegree
$(pn,j_*)$, vanishes on boundaries.
\end{lem}
\begin{proof}
By minimality, we have $d_{k\Ten X}=0$. Moreover, since $\gamma$
fixes $v^{\otimes p}$ over $k$ and no other basis tensor belongs
to its orbit, we have $\lambda_v\gamma=\lambda_v$. Consequently,
\[
        \lambda_v(1-\gamma)=0
        \qquad\text{and}\qquad
        \lambda_v N_G=p\lambda_v=0,
\]
as desired.
\end{proof}

For a cycle of total degree $pn+j_*$ in $\TC(K\Ten X)$, we call
the value of $\lambda_v\pi_{pn,j_*}$ on its image under augmentation
the \emph{diagonal coefficient} with respect to $v$.

Since $\fm=d_K(K_1)$, we may choose $u\in K_1\Ten X_{pn-1}$ such that
\[
            (d_K\otimes 1_X)(u)=-1\otimes d_X(v^{\otimes p}).
\]
Regarding both $1\otimes v^{\otimes p}$ and $u$ as elements of
column $j_*$, we see that the tensor differential of $v^{\otimes p}$
is canceled by the Koszul differential of $u$. The tensor and Tate
differentials of $u$, however, need not vanish. The difficulty is to
make all the necessary corrections while controlling how far the
tensor degree drops.

For a term of Koszul degree $s$ and $X$-degree $i$ we call $q:=i+s$
its \emph{ordinary degree}, so that its total degree in column $j$
is $q+j$. The main technical ingredient in the proof of
Theorem~\ref{thm:tate} is the following result, which we establish
in Section~\ref{sec:diagonal}.

\begin{prop}[Diagonal lift]\label{prop:lift}
For every basis element $v\in F_n$ there is a cycle $z$ of total
degree $pn+j_*$ in $\TC(K\Ten X)$ whose image under augmentation is
$v^{\otimes p}$ in column $j_*$. Every term of $z$ satisfies
\begin{equation}\label{eq:cut}
                    i+2s\ge pn,\qquad\text{equivalently}\qquad
                    s\ge pn-q .
\end{equation}
\end{prop}

\subsection{Removing low degrees}\label{sec:removal}
Assuming Proposition~\ref{prop:lift}, we now turn to the proof of
Theorem~\ref{thm:tate}. Since $K$ has amplitude $e$ as a graded
module, we have $s\le e$, so that the inequality in \eqref{eq:cut} gives
\[
                         i\ge pn-2e.
\]
The proof of Theorem~\ref{thm:tate} below would go through with this
lower bound in place of $pn-\rho$. In particular, since $2n-2e$
tends to infinity with $n$, this already suffices to establish
Tor-persistence in residue characteristic two.

The purpose of Lemma~\ref{lem:removal} is to improve this lower
bound by $\dep(R)$, giving
\[
             i\ge pn-2e+\dep(R)=pn-e-c.
\]
To accomplish this, we make use of the fact that the homology of
$K$ vanishes above degree $c$ by
\cite[Theorem~1.6.17]{BH}. Indeed, if $q<pn-c$, then \eqref{eq:cut}
gives $s>c$, so that $\HH_s(K)=0$. We use this vanishing to remove
all such terms.

\begin{lem}\label{lem:removal}
Let $z$ be a cycle as in Proposition~\ref{prop:lift}. Then $z$ is
homologous in $\TC(K\Ten X)$ to a cycle all of whose terms satisfy
\eqref{eq:cut} and have ordinary degree at least $pn-c$.
In particular, each term has $X$-degree at least $pn-c-e$, and
the diagonal coefficient is unchanged.
\end{lem}
\begin{proof}
Since the total degree is fixed, the ordinary degree $q$ determines
the Tate index. In this proof we therefore index components by their
ordinary and Koszul degrees $(q,s)$.

Among all cycles homologous to $z$ and satisfying \eqref{eq:cut},
choose one, say $z'$, for which the lexicographically least pair
$(q,s)$ occurring in $z'$ is as large as possible. Such a choice
exists since the diagonal coefficient remains one by
Lemma~\ref{lem:functional}, so we have $q\le pn$ and $s\le e$.

Suppose that $q<pn-c$. It follows from \eqref{eq:cut} that
\[
                         s\ge pn-q>c.
\]
Let $u$ be the component of $z'$ of bidegree $(q,s)$. In bidegree
$(q-1,s-1)$, the tensor and Tate differentials could only contribute
from $(q,s-1)$ and $(q-1,s-1)$, respectively, but both components vanish
by minimality of $(q,s)$, so the cycle condition gives $d_Ku=0$.
Since $X_{q-s}$ is free and $\HH_s(K)=0$ by
\cite[Theorem~1.6.17]{BH}, we may choose $w\in K_{s+1}\Ten X_{q-s}$
in the same Tate column such that $d_Kw=u$.

Subtracting the total boundary of $w$ removes $u$ and introduces
terms only in bidegrees $(q,s+1)$ and $(q+1,s+1)$.
As both satisfy \eqref{eq:cut} and are lexicographically larger than
$(q,s)$, this contradicts our choice of cycle. The remaining assertions follow
from the amplitude of $K$ and Lemma~\ref{lem:functional}.
\end{proof}

We may thus arrange that the least tensor degree of each of our
lifts belongs to $I_n$. To obtain the numerical bound in
Theorem~\ref{thm:tate}, we must also account for the possibility
that several of these lifts have the same least tensor degree. We
do so by a refinement of the maximality argument outlined in the
introduction.

\begin{proof}[Proof of Theorem~\ref{thm:tate} assuming Proposition~\ref{prop:lift}]
Set $r:=\rank_R(F_n)$ and $N:=pn+j_*$. By Proposition~\ref{prop:lift}
and Lemma~\ref{lem:removal}, we may choose cycles $z^1,\ldots,z^r$ of
total degree $N$ in $\TC(K\Ten X)$ whose diagonal coefficient vectors
form a basis of $k^{\oplus r}$ and whose least tensor degrees
$i_1,\ldots,i_r$ belong to $I_n$. Among all such choices, we maximize
$\sum_{a=1}^r i_a$.

To see the significance of this choice, write the differential as
$d+D$, where $d$ is the tensor differential and $D$ preserves
tensor degree. Since $dD+Dd=0$, the differential $D$ induces a
differential on the $d$-homology. If $z$ is a cycle of total degree
$N$ and least tensor degree $i$, then the cycle condition gives
\[
             dz_i=0\qquad\text{and}\qquad Dz_i=-dz_{i+1}.
\]
Thus $z_i$ represents a class in the $d$-homology which is itself
a cycle for the differential induced by $D$. Taking homology with
respect to this differential, we obtain a class in
\[
             V_i:=\HH_{N-i}\big(K\Ten\TC(\HH_i(X))\big).
\]
Indeed, on the summand $K_s\Ten\HH_i(X)$ of Tate index $j$, the
differential induced by $D$ is
\[
              d_K\otimes 1+(-1)^{s+i}(1\otimes\delta_j).
\]
Grading these summands by $s+j$, we see that multiplication by
$(-1)^{ij}$ on each summand gives an isomorphism of complexes with
$K\Ten\TC(\HH_i(X))$, where $\HH_i(X)$ is concentrated in degree zero.
Since $\fm$ acts null-homotopically on $K$, each $V_i$ is a
finite-dimensional $k$-vector space.

We claim that for each $i$ the classes in $V_i$ obtained from the
$z^a$ with $i_a=i$ are linearly independent. Indeed, lifting the
coefficients of a nontrivial relation to $R$ would give a linear combination $z$ of these
cycles such that
\[
                z_i=Du_i+dw_{i+1}\qquad\text{with}\qquad du_i=0.
\]
Subtracting the total boundary of $u_i+w_{i+1}$ raises the least
tensor degree of $z$ and, by Lemma~\ref{lem:functional}, preserves
its nonzero vector of diagonal coefficients. Thus the new least
tensor degree is still at most $pn$. Replacing any $z^a$ occurring
with unit coefficient by the resulting cycle preserves the basis
condition and increases $\sum_{a=1}^r i_a$, contradicting our choice
of the cycles.
Consequently, we have $r\le\sum_{i\in I_n}\dim_k V_i$.

We now apply the same argument to cycles representing a basis of
$V_i$, this time maximizing the sum of their least Tate indices.
As these cycles have fixed total degree, their least Tate indices
lie between $N-i-e$ and $N-i$. Here the Tate differential
lowers the Tate index by one while the Koszul differential preserves it.
Thus, since each $K_s$ is free, the components of least Tate
index $j$ determine linearly independent classes in
$\HH_s(K\Ten T_{i,j})$, where $s=N-i-j$.
As the generators defining $K$ lift to a regular system of parameters
of $Q_0$, we obtain by completion
\[
    \dim_k V_i\le \sum_{s=0}^e\dim_k\HH_s(K\Ten T_{i,N-i-s})
              =\sum_{s=0}^e\be_s^{Q_0}(T_{i,N-i-s}).
\]
Combining the two bounds gives the desired inequality by
two-periodicity, since $N\equiv n+1\pmod2$.
\end{proof}

\begin{proof}[Proof of Theorem~\ref{thm:positive}]
Let $F$ be a minimal free resolution of $M$. Since $\pd_R(M)\ge n$,
we have $F_n\ne0$. As $F^{\otimes_R p}$ represents $M^{[p]}$,
Theorem~\ref{thm:tate} gives $\TateH_j(G,\HH_i(M^{[p]}))\ne0$ for
some $i\in I_n$ and $j\in\{0,1\}$, which implies that $\HH_i(M^{[p]})\ne0$.
\end{proof}

\begin{cor}\label{cor:multiples}
If $\pd_R(M)=\infty$ and $r>0$ is divisible by $p$, then $M^{[r]}$ has
unbounded homology.
\end{cor}
\begin{proof}
Let $F$ be a minimal free resolution of $M$ and write $r=pm$.
The complex $F^{\otimes_R m}$ is minimal, and since $\pd_R(M)=\infty$,
it is nonzero in every nonnegative degree. Its $p$-fold tensor power
represents $M^{[r]}$, so by Theorem~\ref{thm:tate}, for each
$n\ge0$ there is some $pn-\rho\le i\le pn$ such that $\HH_i(M^{[r]})\ne0$.
\end{proof}

When the homology modules have finite length, Theorem~\ref{thm:tate}
also gives the following numerical bound.

\begin{cor}\label{cor:finite-length}
With notation as in Theorem~\ref{thm:tate}, if each $\HH_i(X)$ for
$i\in I_n$ has finite length, then we have
\[
 \rank_R(F_n)\le 2^e\sum_{i\in I_n}\ell_R T_{i,0}
              \le 2^e\sum_{i\in I_n}\ell_R\HH_i(X).
\]
\end{cor}
\begin{proof}
If $L$ is a finite-length $R$-module with a $G$-action, then in either
parity we have
\[
 \ell_R\TateH_j(G,L)=\ell_R L-\ell_R((1-\gamma)L)-\ell_R(N_GL).
\]
The Koszul resolution of $k$ over $Q_0$ gives
$\be_s^{Q_0}(L)\le\binom es\ell_R L$, so the result follows from
Theorem~\ref{thm:tate}.
\end{proof}

\begin{ex}\label{ex:quadric}
Even for the residue field of a hypersurface, the factor in the
first inequality of Corollary~\ref{cor:finite-length} must grow
exponentially with $e$.
Indeed, let $k$ be a field of characteristic two and
set $R:=k[[x_1,y_1,\ldots,x_r,y_r]]/(\sum_{j=1}^r x_jy_j)$.
For $i\ge 2r-1$ we claim that
\[
 \be_i^R(k)=2^{2r-1}\quad\text{and}\quad
 \dim_k\TateH_0(G,\Tor_i^R(k,k))=
 \begin{cases}
 2^r & i\equiv r\pmod2,\\
 0 & \text{otherwise}.
 \end{cases}
\]

To describe the action of the flip, we choose representatives for
the homology classes in the tensor square of a resolution of the
residue field. Let $F$ be the Tate resolution of $k$ with exterior variables $u_j,v_j$
of degree one and a divided power variable $w$ of degree two, where
$du_j=x_j$, $dv_j=y_j$, and $dw=\sum_j x_jv_j$. Using primes and
double primes for the two copies of $F$ in $F\Ten F$, we consider the cycles
\[
 U_j:=u'_j+u''_j,\qquad V_j:=v'_j+v''_j,\qquad \text{and} \qquad
 W:=w'+w''+\sum_j u'_jV_j.
\]
The flip and the augmentation $F\Ten F\to k\Ten F$ preserve
the natural divided powers. The augmentation shows that the
classes of $U_IV_JW^{(q)}$ form a basis of $\Tor^R_*(k,k)$,
while the flip fixes each $U_j$ and $V_j$ and sends $W$ to
$W+\sum_j U_jV_j$.

For $i\ge 2r-1$, every exterior monomial of parity $i$ occurs in
degree $i$ with a unique divided power of $W$. Thus, omitting this
divided power identifies $\Tor_i^R(k,k)$ with the part of
\[
                  \La_k(U_1,V_1,\ldots,U_r,V_r)
\]
of parity $i$, giving $\be_i^R(k)=2^{2r-1}$. Since the higher divided
powers of each $U_jV_j$ vanish, the divided power addition formula
identifies the flip with multiplication by
\[
                       \prod_{j=1}^r(1+U_jV_j).
\]
Indeed, when $|I|+|J|=i-2q$, multiplying $U_IV_J$ by more than
$q$ pairs $U_jV_j$ would give exterior degree greater than $i$.
There are no nonzero monomials of parity $i$ in such degrees
since $i\ge 2r-1$.

To compute the Tate homology, it suffices to find a basis permuted by
the flip. Note that in each exterior factor $\La_k(U_j,V_j)$, multiplication
by $1+U_jV_j$ interchanges the first two elements of the basis $\{1,1+U_jV_j,U_j,V_j\}$
and fixes the remaining two. Thus the flip permutes the resulting
tensor product basis. Since each two-element orbit contributes
nothing to Tate homology, only the products obtained by choosing
either $U_j$ or $V_j$ for each $j$ contribute. There are $2^r$ such
products, all of parity $r$, as claimed.

Taking $n=2r$, we have $I_n=[2r-1,4r]\cap\Z$ since $c=1$, and it follows that
\[
  \frac{\be_n^R(k)}{\displaystyle\sum_{i\in I_n}\ell_R T_{i,0}}
  =\frac{2^{2r-1}}{(r+1)2^r}
  =\frac{2^{e/2}}{e+2},
\]
giving $128/80$ for $r=4$.
\end{ex}

\begin{rem}\label{rem:quantitative}
If we retain the Koszul complex in the tensor product, we can
shorten the interval in Theorem~\ref{thm:tate}. Indeed, set $Y:=K\Ten X$.
For every $n\ge0$ we have
\begin{equation}\label{eq:quantitative}
 \rank_R(F_n)
 \le \sum_{q=pn-c}^{pn}\dim_k\TateH_{pn-q}(G,\HH_q(Y))
 \le \sum_{q=pn-c}^{pn}\dim_k\HH_q(Y).
\end{equation}
Indeed, by Lemma~\ref{lem:removal} we may choose the cycles
$z^1,\ldots,z^r$ in the proof of Theorem~\ref{thm:tate} so that their
least ordinary degrees lie in $[pn-c,pn]$ and have maximal sum.
With $d=d_Y$ and $D=\dt$, the components
of least ordinary degree $q$ give linearly independent classes in
$\TateH_{pn+j_*-q}(G,\HH_q(Y))$. Since $\fm$ acts null-homotopically
on $K$, each $\HH_q(Y)$ is a finite-dimensional $k$-vector space,
so both Tate parities give the same dimension by the proof of
Corollary~\ref{cor:finite-length}.
\end{rem}

\subsection{Extensions of a dualizing complex and the Tachikawa Conjecture}
We conclude this section by proving Corollary~\ref{cor:tachikawa}.
In fact, we show that each nonzero Betti number of a dualizing
complex forces the nonvanishing of an Ext module in an explicit
range of degrees.

Suppose $R$ has a dualizing complex $D_R$, and normalize so that $\inf\{i\mid\HH_i(D_R)\ne0\}=0$.
Setting $g:=\dep(R)$, we have
\[
       \Ext_R^j(k,D_R)\cong
       \begin{cases} k & j=g,\\ 0 & j\ne g. \end{cases}
\]
For $R$-complexes $U,V$ we set
$\Ext_R^j(U,V):=\HH_{-j}(\RHom_R(U,V))$ and
$\be_n^R(U):=\dim_k\HH_n(k\Lot U)$.

There is a second advantage to retaining the Koszul complex in
Remark~\ref{rem:quantitative}. Since the homology in each degree is
a $k$-vector space, dualizing into $D_R$ carries nonvanishing
in homological degree $q$ to nonvanishing of Ext in degree $q+g$.

\begin{cor}\label{cor:dualizing}
Suppose $\operatorname{char}(k)=2$. If $\be_n^R(D_R)\ne0$, then we have
\[
     \Ext_R^j(D_R,R)\ne0\quad\text{for some}\quad
                \max\{0,2n-2c\}\le j\le 2n+g .
\]
\end{cor}
\begin{proof}
Let $F$ be a minimal nonnegative free resolution of $D_R$ and set
$Y:=K\Ten F\Ten F$. By Remark~\ref{rem:quantitative}, we have
$\HH_q(Y)\ne0$ for some $2n-c\le q\le 2n$.

Since $\fm$ acts null-homotopically on $Y$, we have
$\mathbf R\Gamma_{\fm}(Y)\simeq Y$ and each $\Ext_R^j(Y,D_R)$
is a $k$-vector space, hence already complete. Thus, with our
normalization of $D_R$, local duality \cite[Lemma~47.18.4]{Stacks}
reduces to Matlis duality up to a shift, and we obtain
\[
\begin{aligned}
    \Ext_R^{q+g}(K\Ten F,R)
       &\cong \Ext_R^{q+g}(Y,D_R)\\
       &\cong \Hom_R(\HH_q(Y),E_R(k))\\
       &\ne 0,
\end{aligned}
\]
where the first isomorphism follows from adjunction and the
homothety isomorphism for $D_R$.

Filtering $K$ by its brutal truncations, whose successive quotients
are finite direct sums of shifts of $R$ in degrees zero through $e$,
we conclude that
\[
    \Ext_R^j(D_R,R)\ne0\quad\text{for some}\quad q+g-e\le j\le q+g.
\]
The result follows since $c=e-g$ and the choice of $F$ implies
that $\Ext_R^j(D_R,R)=0$ for $j<0$.
\end{proof}

\begin{proof}[Proof of Corollary~\ref{cor:tachikawa}]
Shifting $D_R$ preserves eventual vanishing, so we may suppose $D_R$
is normalized. By Corollary~\ref{cor:dualizing}, we have $\be_n^R(D_R)=0$
for $n\gg0$, whence $\pd_R(D_R)<\infty$. Thus $R$ is Gorenstein
(see, e.g., \cite[(7.3.3)]{ABS}).
\end{proof}

\section{Lifting cyclic diagonals in residue characteristic \texorpdfstring{$p$}{p}}
\label{sec:diagonal}
In this section we prove Proposition~\ref{prop:lift}. Fix a basis element $v\in F_n$. Since the brutal truncation
$F_{\le n}$ is a subcomplex of $F$, we may replace $F$ by $F_{\le n}$
and hence assume that $F$ has a finite homogeneous basis $\mathcal B$.

\subsection{Outline}\label{sec:outline}
Recall that we seek a cycle lifting $v^{\otimes p}$ all of whose
terms satisfy $i+2s\ge pn$. We keep the basis $\mathcal B$ fixed and
write $\TC:=\TC(K\Ten X)$. As in Section~\ref{sec:detect}, the
summand of bidegree $(i,s)$ in column $j$ is $K_s\Ten X_i$.
For a component of a map from bidegree $(i,s)$ to $(i',s')$ we write
\[
                \Delta i=i'-i\qquad\text{and}\qquad\Delta s=s'-s.
\]
A bound on these differences
for a map is understood to hold for each of its nonzero components.

Write the differential on $\TC$ as $d=d_K+\dt+A$, where $A=1_K\otimes d_X$.
The difficulty is that each application of $A$ decreases $i$ by one
without increasing $s$. To compensate for this decrease
in tensor degree, in Section~\ref{sec:columns} we construct a graded
automorphism $\Phi$ of $\TC$ such that
\[
       \widetilde d:=\Phi^{-1}d\Phi=d_K+\dt+\widetilde A
       \qquad\text{with}\qquad
       \Delta i+2\Delta s\ge0\ \text{for }\widetilde A .
\]

As in Section~\ref{sec:cyclic}, we make use of the action of $G$ to
isolate the diagonal basis tensors. To this end, let $C$ denote the
graded summand of $\TC$ spanned in each column over $K$ by the
tensors $x^{\otimes p}$, with $x\in\mathcal B$. With respect to
$d_K+\dt$, the complementary summand is contractible, since each
off-diagonal basis tensor has a free orbit under $G$.

Although $C$ need not be a subcomplex for either $d$ or $\widetilde d$,
in Section~\ref{sec:nonconstant} we use this contracting homotopy to
transfer these differentials to $C$. More precisely, we construct
differentials
\[
             D=d_K+\dt+Q
             \qquad\text{and}\qquad
             \widetilde D=d_K+\dt+\widetilde Q
\]
on $C$ such that each cycle lifts to a cycle for the corresponding
differential on $\TC$ with the prescribed diagonal component.

The advantage of working on $C$ is that its tensor degrees are
multiples of $p$. Thus, while $Q$ still has $\Delta s=0$, we now
have $\Delta i\le-p$. On the other hand, $\widetilde Q$ retains
the bound $\Delta i+2\Delta s\ge0$. The significance of the latter
inequality is that it is preserved under composition, and hence
also holds for the map used to lift cycles from $(C,\widetilde D)$
to $(\TC,\widetilde d)$.

To take account of the Koszul and Tate differentials as well,
recall that if $j\equiv1+(p-1)|x|\pmod2$, then on $Kx^{\otimes p}$
we have $\delta_j=0$ and $\delta_{j+1}=p\cdot\mathrm{id}$ by
\eqref{eq:parity}. Thus the summands corresponding to $x^{\otimes p}$ in columns
$j+1$ and $j$ form a shift of $K\Ten K_R(p)$ with respect to
$d_K+\dt$. Counting the degree $\epsilon$ in $K_R(p)$ along with
the Koszul degree $s$, we set
\[
                         L:=i+2(s+\epsilon)-pn .
\]
Both $d_K$ and $\dt$ have $\Delta L=-2$, and the bound on $Q$
will give $\Delta L\le-2$ for $D$. Thus $Du$ is supported in
$L<0$ whenever $u$ is supported in $L<2$. In
Section~\ref{sec:separate} we use the comparison
$V\colon(C,D)\to(C,\widetilde D)$ to choose such a $u$ for which
the part of $Vu$ in $L<2$ is precisely $v^{\otimes p}$ in column $j_*$.
The bound on $\widetilde Q$ then forces $\widetilde D(Vu)$ to be
supported in $L\ge0$. We will see that this implies $Du=0$.
We summarize the notation below.

\begin{center}
\begin{tabular}{ll}
\toprule
$i,\ s$ & tensor and Koszul degrees in $K_s\Ten X_i$\\
$q=i+s$ & ordinary degree\\
$j$ & Tate index, with total degree $q+j$\\
$\epsilon$ & degree in $K_R(p)$, zero in the columns specified by
\eqref{eq:parity} and one otherwise\\
$L$ & $i+2(s+\epsilon)-pn$ on a diagonal basis tensor\\
$D,\ \widetilde D$ & differentials on $C$ induced by $d$ and $\widetilde d$, respectively\\
\bottomrule
\end{tabular}
\end{center}

\subsection{Conjugating the differential}\label{sec:columns}
We first work with a single copy of $F$. Set $E:=K\Ten F$ and
write $d_E=d_K+\partial$, where $\partial=1\otimes d_F$.
For any differential on $E$, write the image of
$x\in\mathcal B$ of degree $a$ as $\sum_y\lambda_y y$. For
$\lambda_y\ne0$ and $t:=a-|y|$, we have
\[
              |\lambda_y|+|y|=a-1,\qquad\text{and so}\qquad
              \lambda_y\in K_{t-1}.
\]
Replacing $x$ by $\lambda_y y$ in one tensor factor thus gives
$\Delta i+2\Delta s=-t+2(t-1)=t-2$. Hence it suffices to eliminate
the coefficients in $K_0=R$.

Write $d_Fx=\sum_y a_{yx}y$, where $|y|=a-1$. By minimality we
may choose $b_{yx}\in K_1$ with $d_K b_{yx}=a_{yx}$, and we define a
degree zero $K$-linear map $U\colon E\to E$ by
\[
                    Ux:=x-\sum_y b_{yx}y .
\]
Since $(1-U)(K_s\Ten F_a)\subseteq K_{s+1}\Ten F_{a-1}$,
we have $(1-U)^{n+1}=0$ and $U^{-1}=\sum_{r=0}^n(1-U)^r$.
By the Leibniz rule we obtain
\[
 d_E(Ux)=d_Fx-\sum_y(d_Kb_{yx})y+\sum_y b_{yx}d_Fy
        =\sum_y b_{yx}d_Fy\in K_1\Ten F_{a-2},
\]
and consequently, writing $U^{-1}d_EU=d_K+\widetilde\partial$, we have
\[
   \widetilde\partial(x)=U^{-1}d_E(Ux)
           \in\bigoplus_{t\ge2}K_{t-1}\Ten F_{a-t}.
\]

Since $U$ is $K$-linear, the Leibniz rule gives
$\widetilde\partial(\lambda x)=(-1)^{|\lambda|}\lambda\widetilde\partial(x)$
for homogeneous $\lambda\in K$.

Under the identification $E^{\otimes_K p}\cong K\Ten X$, the map
$\Phi:=U^{\otimes_K p}$ commutes with signed rotation and hence
induces a graded automorphism of $\TC$. Thus we have
\[
 \Phi^{-1}d\Phi=d_K+\dt+\widetilde A,
 \qquad\text{where}\qquad
 \widetilde A:=
 \sum_{r=1}^p
 1_E^{\otimes_K(r-1)}
 \otimes_K\widetilde\partial
 \otimes_K1_E^{\otimes_K(p-r)}.
\]
In summary, the possible pairs $(\Delta i,\Delta s)$ are
\[
\begin{array}{c|ccc}
 & A & \widetilde A & \Phi^{\pm1}-1\\ \hline
(\Delta i,\Delta s)&(-1,0)&(-t,t-1),\ t\ge2&(-r,r),\ r\ge1 .
\end{array}
\]
For $n=1$ this already proves Proposition~\ref{prop:lift}. Indeed,
$\widetilde\partial(v)=0$, so $v^{\otimes p}$ in column $j_*$ is
a cycle for $\widetilde d$ by \eqref{eq:parity}. Its image under
$\Phi$ is then the desired cycle for $d$.

\subsection{Transferring the differential to the diagonal summand}\label{sec:nonconstant}
Set $d_0:=d_K+\dt$. For this differential the diagonal basis
tensors span a subcomplex $C$ of $\TC$.
Let $\iota\colon C\to\TC$ and $\pi\colon\TC\to C$ denote inclusion
and projection. We wish to modify these maps so as to obtain chain
maps for $d$ and a suitable differential on $C$. We give the
argument for $d$, using tildes for the corresponding maps for
$\widetilde d$ (see also \cite{Crainic}).

Since $p$ is prime, the orbit of each off-diagonal basis tensor $w$ spans
a copy of $R[G]$ with basis $w,\gamma w,\ldots,\gamma^{p-1}w$.
The Tate complex on this orbit is split exact over $R$, since the
images of $1-\gamma$ and $N_G$ are the augmentation ideal and
$RN_G$, respectively, both direct summands. Choose a contracting
homotopy for the maps $\delta_j$ on each such orbit. In bidegree
$(i,s)$ extend this homotopy over $K_s$ with sign $(-1)^{i+s}$
and set it equal to zero on $C$. The resulting map $h$ preserves
$(i,s)$ and satisfies
\[
       d_0h+hd_0=1-\iota\pi \qquad \text{and} \qquad \pi h=h\iota=0,
\]
since the sign gives $d_Kh+hd_K=0$.

Since $\Delta i<0$ for both $A$ and $\widetilde A$ when $0\le i\le pn$,
we have $(hA)^{pn+1}=(Ah)^{pn+1}=0$, and likewise for $\widetilde A$.
We may thus set
\[
 J:=(1+hA)^{-1}\iota,\qquad \Pi:=\pi(1+Ah)^{-1},\qquad \text{and} \qquad 
 Q:=\pi AJ=\Pi A\iota ,
\]
where the last equality follows from $(1+Ah)A=A(1+hA)$.
To see why these maps suffice, note that $d^2=d_0^2=0$ gives
$Ad=-d_0A$ and $dA=-Ad_0$. Then from the definition of $h$ we obtain
\[
\begin{aligned}
 (1+hA)d&=d_0(1+hA)+\iota\pi A \qquad \text{and} \\
 d(1+Ah)&=(1+Ah)d_0+A\iota\pi .
\end{aligned}
\]
Applying the first equality to $J$ and composing the second on
the left with $\Pi$, we see that for $D:=d_0|_C+Q$ we have
\[
                     dJ=JD\qquad\text{and}\qquad\Pi d=D\Pi .
\]
Since $\pi J=1$, it follows that $D^2=0$.

\subsection{Comparing the two differentials}\label{sec:compare}
Although $\Phi$ need not carry $C$ into itself, we can compare
the two differentials on $C$ by the composite
\[
 (C,D)\xrightarrow{\ J\ }(\TC,d)
       \xrightarrow{\ \Phi^{-1}\ }(\TC,\widetilde d)
       \xrightarrow{\ \widetilde\Pi\ }(C,\widetilde D).
\]
Thus, setting $V:=\widetilde\Pi\Phi^{-1}J$, we have
\begin{equation}\label{eq:intertwine}
                       \widetilde D V=VD .
\end{equation}
Expanding the finite inverses in Section~\ref{sec:nonconstant},
we see that every summand of $J-\iota$, $\Pi-\pi$, and $Q$ contains
at least one factor of $A$, and all other factors preserve both
tensor and Koszul degree. The analogous statement holds for
$\widetilde A$. Since the differences in degree are additive under
composition, it follows from Section~\ref{sec:columns} that all six
maps strictly decrease tensor degree. More precisely, for each
nonzero component of any of these maps $f$, we have
\begin{equation}\label{eq:twobounds}
 \Delta i<0 \qquad\text{and}\qquad
 \begin{cases}
  \Delta s=0
    &\text{if } f\in\{J-\iota,\Pi-\pi,Q\},\\
  \Delta i+2\Delta s\ge0
    &\text{if } f\in\{\widetilde J-\iota,\widetilde\Pi-\pi,\widetilde Q\}.
 \end{cases}
\end{equation}
Since $\pi\iota=1$ and $\Delta i<0$ for $\Phi^{-1}-1$,
we also have $\Delta i<0$ for $V-1$. In particular, $V$ is
invertible.

\subsection{Lifting the diagonal}\label{sec:separate}
\begin{proof}[Proof of Proposition~\ref{prop:lift}]
Let $v_*$ denote $v^{\otimes p}$ in column $j_*$. On $y^{\otimes p}$
in column $j$ we have $i=p|y|$, and we set
\[
 \epsilon\in\{0,1\},\qquad
 \epsilon\equiv j-1-(p-1)|y|\pmod 2,\qquad \text{and} \qquad
 L:=i+2(s+\epsilon)-pn .
\]
By \eqref{eq:parity} we have $d_0v_*=0$ and $L(v_*)=0$.
Moreover, each nonzero component of $\dt$ has source with
$\epsilon=1$ and target with $\epsilon=0$, so $\Delta L=-2$
for both $d_K$ and $\dt$.

We claim that $\Delta L\le-2$ for $D$, and it remains to consider
a component of $Q$ from $x^{\otimes p}$ to $y^{\otimes p}$.
Setting $t:=|x|-|y|$, we have $t\ge1$ by \eqref{eq:twobounds}.
Since $Q$ has total degree $-1$, we obtain
\[
 \Delta i=-pt,\qquad \Delta s=0,\qquad \Delta j=pt-1,\qquad \text{and} \qquad
 \Delta\epsilon\equiv pt-1+(p-1)t\equiv t-1\pmod2 .
\]
Thus $\Delta\epsilon=0$ if $t=1$, and otherwise
$\Delta\epsilon\le1$. In either case $\Delta L=-pt+2\Delta\epsilon\le-2$.

For each integer $a$, let $P_a$ be the projection onto the summands
$C_{<a}$ of $C$ with $L<a$. Since $\Delta i<0$ for $V-1$ and
$P_a$ preserves $i$, the endomorphism $V_a:=P_aV|_{C_{<a}}$ satisfies $(V_a-1)^{pn+1}=0$. In particular, $V_a$ is invertible.

We wish to choose $u\in C_{<2}$ so that $Vu$ agrees with $v_*$
in $L<2$, and we thus set $u:=V_2^{-1}v_*$ and $w:=Vu$.
Then $Du\in C_{<0}$, while $w-v_*$ is supported in $L\ge2$, and it follows that $d_0w$ is supported in $L\ge0$. Moreover, every
term of $w$ satisfies $i+2s\ge pn$, since this holds for $v_*$
and $L\ge2$ implies $i+2s-pn=L-2\epsilon\ge0$.
By \eqref{eq:twobounds} the same bound holds for $\widetilde Qw$,
so $P_0\widetilde D w=0$. Hence \eqref{eq:intertwine} gives
\[
                   0=P_0\widetilde D w=P_0VDu=V_0Du .
\]
Since $V_0$ is invertible, we obtain $Du=0$ and hence $\widetilde D w=0$.

Consequently, $z:=\Phi\widetilde Jw$ is a cycle for $d$ of total
degree $pn+j_*$. Both $\widetilde J$ and $\Phi$ satisfy
$\Delta i+2\Delta s\ge0$, so $z$ satisfies \eqref{eq:cut}.
Since $V_2^{-1}-1$, $V-1$, $\widetilde J-\iota$, and $\Phi-1$
all satisfy $\Delta i<0$, the component of $z$ of tensor degree
$pn$ is $v_*$. Every other term has $s>0$ by \eqref{eq:cut},
so only $v_*$ survives augmentation.
\end{proof}

This completes the proof of Theorem~\ref{thm:tate} and hence of Theorem~\ref{thm:positive}.

\section{From the antipode to a Koszul three-cycle}\label{sec:square}

For the remainder of the paper, $k$ denotes an arbitrary field unless
otherwise specified. Recall that in Theorem~\ref{thm:negative} we seek a module
whose derived tensor square has homology only in degree zero, although
every higher derived tensor power has nonzero homology in each
positive degree. 

\subsection{The parabola over an exterior algebra}\label{sec:dg}
As in the introduction, we let $E:=\La_k(\alpha,\beta)$ with zero
differential, where $|\alpha|=1$ and $|\beta|=3$ are homological
degrees. We begin by realizing the two coordinates of the parabola
as operators on a resolution of $k$. The acyclic closure of $k$
over $E$ is given by
\[
 G:=E\langle x,y\rangle,\qquad
 |x|=2,\quad |y|=4,\qquad \text{with} \qquad
 \dd x=\alpha \quad \text{and} \quad \dd y=\beta
\]
(see \cite[Construction~2.8 and the proof of Proposition~5.4]{BL}).
Setting $g_{ij}:=x^{(i)}y^{(j)}$ for $i,j\ge0$, let $u$ and $v$
denote the divided power derivations of $G$ over $E$ given by
\[
        u(g_{ij})=g_{i-1,j}\qquad\text{and}\qquad
        v(g_{ij})=g_{i,j-1}.
\]
Here and below, basis elements with negative subscripts are taken to be zero.
Thus $u$ and $v$ are commuting chain maps of homological degrees
$-2$ and $-4$, respectively, and we have
\[
                      \dd_G=\alpha u+\beta v.
\]
For the augmentation $\varepsilon\colon G\to k$, the map
$\varepsilon u^iv^j$ is dual to $g_{ij}$. Consequently, we have
an isomorphism of cohomologically graded $k$-algebras
\[
          \Ext_E^*(k,k)\cong k[u,v],\qquad |u|=2,\quad |v|=4,
\]
where we use the same notation for the operators and their
corresponding cohomology classes.

To realize the parabola $C_\lambda$ for $\lambda\in k$, we impose
its equation $v=\lambda u^2$ directly on the resolution of $k$.
More precisely, let $P_\lambda$ be the kernel in the short exact
sequence
\[
 0\longrightarrow P_\lambda\longrightarrow G
 \xrightarrow{\ v-\lambda u^2\ }\Sigma^4G\longrightarrow0.
\]
Indeed, on the $k$-span of the $g_{ij}$ the indicated map is the
degreewise dual of multiplication by $v-\lambda u^2$ on $k[u,v]$.
Thus it is surjective, and the basis dual to the monomials $u^m$
in the quotient gives an $E$-basis of $P_\lambda$ consisting of
the elements
\[
                  f_m:=\sum_{i+2j=m}\lambda^j g_{ij}.
\]
Consequently, we have
\begin{equation}\label{eq:parabola}
 P_\lambda=\bigoplus_{j\ge0} E f_j,\qquad |f_j|=2j,\qquad
\text{with} \qquad \dd f_j=\alpha f_{j-1}+\lambda\beta f_{j-2}.
\end{equation}

It follows from the short exact sequence above that
$\HH(P_\lambda)\cong k\oplus\Sigma^3 k$
as homologically graded $k$-vector spaces, while applying $\Hom_E(-,k)$
gives
\[
           \Ext_E^*(P_\lambda,k)\cong k[u,v]/(v-\lambda u^2)
\]
as $k[u,v]$-modules. Thus $P_\lambda$ has finite-dimensional
homology and support $C_\lambda$, and is not perfect.

We now see how the antipode enters the computation of Tor. Set
$P:=P_{\lambda_1}\otimes_E\cdots\otimes_E P_{\lambda_r}$. By
\eqref{eq:parabola} each factor is semifree, so $P$ computes the
derived tensor product. Let $u_j$ denote the action of $u$ on the
$j$th factor. Since $u(f_m)=f_{m-1}$ and $v=\lambda_j u^2$ on
$P_{\lambda_j}$, we have
\[
       \dd_P=\alpha\sum_{j=1}^r u_j
             +\beta\sum_{j=1}^r\lambda_j u_j^2 .
\]
Indeed, the $f_m$ have even degree, so moving $\alpha$ and $\beta$
past the preceding basis elements introduces no signs.

Set $S:=k[t_1,\ldots,t_r]$. We claim that the degreewise $k$-dual
of $P$ is the Koszul complex $\mathcal K:=K_S(\ell,q)$ on the two
forms 
\begin{equation}\label{eq:add}
 \ell:=\sum_{j=1}^r t_j\qquad\text{and}\qquad
 q:=\sum_{j=1}^r\lambda_jt_j^2 
\end{equation}
defining $C:=S/(\ell,q)$.
To see this, write $f_{\boldsymbol m}:=f_{m_1}\otimes\cdots\otimes f_{m_r}$.
In the dual complex, with differential $\delta(\varphi)=\varphi\dd_P$,
identify the basis dual to
$f_{\boldsymbol m},\alpha f_{\boldsymbol m},\beta f_{\boldsymbol m},
\alpha\beta f_{\boldsymbol m}$ with
\[
 t^{\boldsymbol m},\qquad t^{\boldsymbol m}\alpha^*,\qquad
 t^{\boldsymbol m}\beta^*,\qquad
 t^{\boldsymbol m}(\alpha^*\wedge\beta^*),
 \qquad\text{where}\quad t^{\boldsymbol m}:=\prod_j t_j^{m_j}.
\]
Composing the functional dual to $f_{\boldsymbol m}$ with $u_j$
gives the functional dual to $f_{\boldsymbol m+\boldsymbol e_j}$,
where $\boldsymbol e_j$ is the $j$th unit vector. Thus the transpose
of $u_j$ is multiplication by $t_j$. It follows that $\delta$ is
$S$-linear, and on the exterior basis we have
\[
 \delta(1)=0,\qquad \delta(\alpha^*)=\ell,\qquad
 \delta(\beta^*)=q,\qquad\text{and}\qquad
 \delta(\alpha^*\wedge\beta^*)=\ell\beta^*-q\alpha^*,
\]
with the minus sign in the last equality owed to the fact that $\beta\alpha=-\alpha\beta$.

The Koszul degree counts exterior factors, while the cohomological
degree $a$ is determined by $\mathcal K^a=\Hom_k(P_a,k)$. In this
order the bidegrees of $t_j,\alpha^*,\beta^*$ are $(0,2),(1,1),(1,3)$,
respectively, and $\delta$ has bidegree $(-1,1)$. Thus, forgetting
the gradings, we have
\[
 \bigoplus_a\Hom_k(\HH_a(P),k)
   \cong\bigoplus_a\HH^a(\mathcal K)
   \cong\bigoplus_{i=0}^2\HH_i(K_S(\ell,q)).
\]
The Koszul homology modules on the right are finitely generated
over $C$, and $\HH_0(K_S(\ell,q))=C$. Since each $P_a$ is
finite-dimensional, $P$ has unbounded homology if and only if
$\dim_k C=\infty$, equivalently, if and only if $\dim(C)>0$.

Geometrically, $\dim(C)>0$ means that we can choose points
\[
       (t_1,\lambda_1t_1^2),\ldots,(t_r,\lambda_rt_r^2)
\]
on the corresponding parabolas over $\bar k$, not all zero, whose
sum is zero. For two factors, one point must therefore be the
image of the other under the antipode $(u,v)\mapsto(-u,-v)$.
Thus the derived tensor product has bounded homology precisely when
\[
 C_{\lambda_1}\cap(-C_{\lambda_2})=\{0\}
       \quad\Longleftrightarrow\quad\lambda_1+\lambda_2\ne0.
\]
For $r\ge3$, however, the height theorem gives $\dim(C)\ge r-2>0$.

\subsection{The two exterior generators over a ring}\label{sec:fold}
To carry out the construction of $P_\lambda$ over an ordinary ring,
we seek Koszul cycles representing $\alpha$ and $\beta$. Adjoining
a linear form $y$ with $y^2=0$ supplies the one-cycle $ye_y$. To
obtain linear resolutions, we will likewise represent $\beta$ by
a three-cycle with linear coefficients.

Let $H$ be a standard graded Artinian $k$-algebra with $H_0=k$.
Fix linear forms $\boldsymbol x=x_1,\ldots,x_n$ with $n\ge3$ and set
\[
       V:=\La k^n,\qquad K:=K_H(\boldsymbol x)=H\kk V,\qquad \text{and} \qquad
       \dd:=\sum_{i=1}^n x_i\iota_i .
\]
Here $\iota_i$ denotes contraction by the $i$th dual basis vector.
Explicitly, for $I=\{i_1<\cdots<i_\ell\}$ we set
$e_I:=e_{i_1}\cdots e_{i_\ell}$, with $e_\varnothing=1$, and have
\[
 \iota_i(e_I)=\sum_{a=1}^\ell(-1)^{a-1}\delta_{i,i_a}
                         e_{I\setminus\{i_a\}} .
\]
In particular, $\dd e_i=x_i$. For the image of $\beta$ we take
\begin{equation}\label{eq:cycle}
       b:=\sum_{|I|=3} z_I e_I,\qquad z_I\in H_1,\qquad \text{and} \qquad \dd b=0 .
\end{equation}
Let $L_b$ denote left multiplication by $b$ and set
\[
      D_\lambda:=\dd+\lambda L_b,\qquad
      \sigma(v):=(-1)^{|v|}v,\qquad \text{and} \qquad d:=\dim_k V=2^n .
\]
Since $b$ is an odd cycle in the strictly graded commutative
algebra $K$, we have $b^2=0$, so $D_\lambda^2=\lambda L_{\dd b}=0$.
We also have $D_\lambda\sigma=-\sigma D_\lambda$ since $D_\lambda$ changes
exterior parity, and we write
$\HH(K,D_\lambda):=\ker(D_\lambda)/\im(D_\lambda)$.
Since $D_\lambda$ raises coefficient degree by one, we may also
view $K$ as a cochain complex with $K^j=H_j\kk V$. We write
$\HH^j(K,D_\lambda)$ for the summand of $\HH(K,D_\lambda)$ in
coefficient degree $j$.

Since $\dd$ lowers exterior degree by one and $L_b$ raises it
by three, both lower it by one modulo four, and for each $q\in\Z$
we therefore set
\[
       \V q:=\bigoplus_{\ell\equiv q\bmod 4}\La^\ell k^n \qquad \text{and}
       \qquad K_{\bar q}:=H\kk\V q,
\]
and then we have $D_\lambda(K_{\bar q})\subseteq K_{\overline{q-1}}$.

Now set $R:=H[y]/(y^2)$ with $\deg(y)=1$. With these choices we obtain
the desired map of differential graded algebras
\begin{equation}\label{eq:dgmap}
 E\longrightarrow B:=K_R(\boldsymbol x,y) \qquad \text{given by} \qquad
              \alpha\longmapsto y e_y \quad \text{and } \quad \beta\longmapsto b .
\end{equation}

\step{Why we seek exactness of $D_1$}
We would like extension of scalars along \eqref{eq:dgmap} to
preserve the boundedness of homology obtained in Section~\ref{sec:dg}.
Since $\HH_0(E)=k$, homological truncations express every differential
graded $E$-module with finite-dimensional homology as an iterated
extension of shifts of $k$ in the derived category. Thus it
suffices to consider $k$.

Since $\La_k(\alpha)\to K_{k[y]/(y^2)}(y)$ is a quasi-isomorphism,
in the derived category of $H$ we have
\[
         B\otimes_E^{\mathbf L}k
            \simeq K\otimes_{\La_k(\beta)}^{\mathbf L}k .
\]
As in Section~\ref{sec:dg}, the acyclic closure of $k$ over
$\La_k(\beta)$ is $\La_k(\beta)\langle w\rangle$ with $|w|=4$
and $\dd w=\beta$. After tensoring with $K$ over $\La_k(\beta)$,
we have
\[
 \dd(u w^{(j)})=(\dd u)w^{(j)}+bu w^{(j-1)}
 \qquad \text{for} \quad u\in K,\ j\ge0,
\]
where $w^{(-1)}=0$. Writing $K_\ell=H\kk\La^\ell k^n$, for $m\ge n$
we have an isomorphism
\[
 \bigoplus_{j\ge0} K_{m-4j}w^{(j)}
       \xrightarrow{\ \cong\ } K_{\bar m} \qquad \text{given by} \qquad
       u w^{(j)}\longmapsto u .
\]
Thus for $m\ge n+1$ the differential in degree $m$ is
$D_1\colon K_{\bar m}\to K_{\overline{m-1}}$. Since each of the
four residue classes occurs infinitely often, $B\otimes_E^{\mathbf L}k$
has bounded homology if and only if $D_1$ is exact.

\step{The periodic resolutions}
We now replace $k$ by $P_\lambda$ and examine the terms of
$B\otimes_E P_\lambda$ in high homological degrees. Give $e_i,e_y$
internal degree one, so that the images of $\alpha$ and $\beta$ in
\eqref{eq:dgmap} have internal degrees two and four, respectively.
Giving $f_j$ internal degree $2j$ makes the differential homogeneous
of internal degree zero. For $j\ge0$ we set
\[
              h_{2j}:=f_j\qquad\text{and}\qquad
              h_{2j+1}:=e_y f_j,
\]
with $h_a=0$ for $a<0$. Thus $h_a$ has both homological and
internal degree $a$ for $a\ge0$. As $-e_y b=b e_y$,
\eqref{eq:parabola} and \eqref{eq:dgmap} give
\[
              \dd h_a=yh_{a-1}+\lambda b h_{a-4}.
\]
The elements $e_Ih_a$ with $a\ge0$ form an $R$-basis of
$B\otimes_E P_\lambda$. For each $I$ and each $m\ge |I|$, the unique
such element of homological degree $m$ with exterior factor $e_I$
is $e_Ih_{m-|I|}$, which also has internal degree $m$.
Thus for $m\ge n$ we have an isomorphism of graded $R$-modules
\[
 \phi_m\colon R(-m)\kk V\longrightarrow (B\otimes_E P_\lambda)_m
 \qquad \text{given by} \qquad 1\otimes v\longmapsto vh_{m-|v|},
\]
where the copy of $V$ in the source is placed in internal degree
zero and $|v|$ denotes exterior degree.
The Leibniz rule then gives
\begin{equation}\label{eq:matrix}
           \phi_{m-1}^{-1}\dd\phi_m=\Psi_\lambda:=D_\lambda+y\sigma
\end{equation}
for $m\ge n+1$, and thus the same matrix $\Psi_\lambda$ occurs in every sufficiently high degree.
Our next result shows that repeating this matrix gives a minimal
free resolution of its cokernel and allows us to compute Tor.

\begin{prop}\label{prop:criterion}
Let $M_\lambda:=H\kk V$ with the exterior basis in internal degree
zero and let $y$ act by $D_\lambda$.
The $d\times d$ matrix $\Psi_\lambda$ of linear forms in
\eqref{eq:matrix} satisfies $\Psi_\lambda^2=y^2 I$ over $H[y]$,
and the minimal graded free resolution of $M_\lambda$ over $R$ is
\[
 \cdots\longrightarrow R(-2)^{\oplus d}\xrightarrow{\ \Psi_\lambda\ }
 R(-1)^{\oplus d}\xrightarrow{\ \Psi_\lambda\ }R^{\oplus d}
 \longrightarrow M_\lambda\longrightarrow0 .
\]
For every $i>0$, we have
\[
   \Tor_i^R(M_\lambda,M_\mu)=0
       \quad\Longleftrightarrow\quad \HH(K,D_{\lambda+\mu})=0 .
\]
In particular, if $D_1$ is exact, this vanishing is equivalent to
$\lambda+\mu\ne0$.
\end{prop}
\begin{proof}
Since $D_\lambda$ anticommutes with $\sigma$, we have
$\Psi_\lambda^2=y^2I$. Thus $(\Psi_\lambda,\Psi_\lambda)$ is a
matrix factorization of $y^2$ in the sense of Eisenbud \cite{Eis},
giving an exact complex over $R$ which is minimal by linearity.

To identify the cokernel, we compare $\Psi_\lambda$ with the
presentation $yI-D_\lambda$ coming from the action of $y$.
Let $\operatorname{rev}$ denote the map reversing exterior products,
so that in exterior degree $\ell$ it acts by $(-1)^{\binom{\ell}{2}}$.
Since the two terms of $D_\lambda$ change exterior degree by $-1$
and $3$, we have
\[
              \Psi_\lambda\sigma=\operatorname{rev}\circ(yI-D_\lambda)
                  \circ\operatorname{rev}^{-1}.
\]
Thus the cokernel of $\Psi_\lambda$ is $M_\lambda$.

Tensoring the resolution with $M_\mu$ produces the differential $D$
on $T:=K\otimes_H K$ given by
\[
 D(v\otimes w)=D_\lambda(v)\otimes w+(-1)^{|v|}v\otimes D_\mu(w)
\]
for homogeneous $v,w\in K$. For $a\in K$ write $a^{(1)}:=a\otimes1$
and $a^{(2)}:=1\otimes a$. Thus, with the usual exterior
multiplication on $T$, we have
\[
 D=\dd+L_{\lambda b^{(1)}+\mu b^{(2)}} \qquad \text{and} \qquad
 \dd e_p^{(1)}=\dd e_p^{(2)}=x_p\quad(1\le p\le n).
\]
In coefficient degree $j$ we have $T^j=H_j\kk V\kk V$. Thus for
each $i>0$ and $j\in\Z$ we have
\[
        \Tor_i^R(M_\lambda,M_\mu)_{i+j}\cong\HH^j(T,D).
\]

We claim that identifying the two sets of exterior generators
preserves exactness and, when cohomology is nonzero, its least
degree. To this end, replace $e_p^{(2)}$ by
$\eta_p:=e_p^{(2)}-e_p^{(1)}$ for $1\le p\le n$. This is a change
of exterior basis, and $\dd\eta_p=0$ gives
$D(\eta_p u)=-\eta_pD(u)$ since $b^{(1)}$ and $b^{(2)}$ are odd.

Set $T_0:=T$ and $T_p:=T_{p-1}/\eta_p T_{p-1}$, writing $D$ also
for the induced differentials. In $T_{p-1}$, the exterior monomials
containing $\eta_p$ form an $H$-basis of both the kernel and the
image of multiplication by $\eta_p$. Since $\eta_p$ has coefficient degree
zero, we obtain a short exact sequence of cochain complexes
\[
 0\longrightarrow(T_p,-D)
 \xrightarrow{\ \bar u\mapsto\eta_p u\ }(T_{p-1},D)
 \longrightarrow(T_p,D)\longrightarrow0.
\]
The surjection identifies the two copies of $e_p$, while the
injection multiplies by their difference.
If $T_p$ is exact, then so is $T_{p-1}$. Otherwise, taking $a$
minimal with $\HH^a(T_p)\ne0$, the long exact sequence gives
\[
 \HH^j(T_{p-1})=0\quad(j<a)\qquad\text{and}\qquad
 \HH^a(T_p)\xhookrightarrow{\ \eta_p\ }\HH^a(T_{p-1}),
\]
which proves the claim. In $T_n$ both $e_p^{(1)}$ and $e_p^{(2)}$
map to $e_p$, so $\lambda b^{(1)}+\mu b^{(2)}$ maps to
$(\lambda+\mu)b$. Thus $(T_n,D)\cong(K,D_{\lambda+\mu})$.

Finally, for $c\in k^\times$ define $F_c$ on $H_j\kk\La^\ell k^n$
as multiplication by $c^{\lfloor(j+\ell)/4\rfloor}$. Since $\dd$
preserves $j+\ell$ while $L_b$ increases it by four, we have
$F_cD_1F_c^{-1}=\dd+cL_b=D_c$. For $c=0$, we recover the
Koszul differential, and the class of $1$ is nonzero in
$\HH^0(K,\dd)$.
\end{proof}

\begin{ex}\label{ex:triple}
The role of $\lambda+\mu$ in the linear strand of Tor is already
visible when $n=3$. Let $k$ be any field and set
\[
 H:=\frac{k[x_1,x_2,x_3]}{(x_1,x_2,x_3)^2},
 \qquad R:=H[y]/(y^2),\qquad \text{and} \qquad b:=x_1e_1e_2e_3 .
\]
Since $H_+^2=0$, we have $\dd b=0$, and the matrices $\Psi_\lambda$
in \eqref{eq:matrix} have size $8\times8$.

In coefficient degree zero the kernel of the Koszul differential
is spanned by $1$, while its image has no component in exterior
degree three. Multiplication by $b$ sends $1$ to $x_1e_1e_2e_3$
and annihilates every element of positive exterior degree.
Thus $D_c$ is injective in coefficient degree zero precisely when
$c\ne0$. Since identifying the two sets of exterior generators
preserves the least degree of nonzero cohomology, it follows from
the proof of Proposition~\ref{prop:criterion} that for every $i>0$
we have
\[
 \Tor_i^R(M_\lambda,M_\mu)_i=0
       \quad\Longleftrightarrow\quad \lambda+\mu\ne0 .
\]

The remaining strand, however, never vanishes. Indeed, since
$\dim_k V=8$ and $\dim_k H_1=3$, the complex $(T,D)$ in the proof
of Proposition~\ref{prop:criterion} consists of a single map
\[
                       k^{64}\longrightarrow k^{192} .
\]
Thus by rank-nullity, for every $i>0$ we have
\[
 \dim_k\Tor_i^R(M_\lambda,M_\mu)_{i+1}
       =128+\dim_k\Tor_i^R(M_\lambda,M_\mu)_i .
\]
We return to this example in Section~\ref{sec:triples}, where it
serves as the starting point for the construction of our
counterexamples.
\end{ex}

\subsection{Higher tensor products}\label{sec:higher}
When $\lambda+\mu=0$, the successive injections in the proof of
Proposition~\ref{prop:criterion} carry the class of $1$ to the
class of
\[
                 \prod_{p=1}^n(e_p^{(2)}-e_p^{(1)}).
\]
Thus for each $i>0$ this product represents a nonzero element of
$\Tor_i^R(M_\lambda,M_{-\lambda})_i$. We now use the same idea
to carry cycles over $E$ to cycles over $R$ for any number of factors.

For $r\ge2$, set $P:=P_{\lambda_1}\otimes_E\cdots\otimes_E P_{\lambda_r}$
as in Section~\ref{sec:dg} and $W_j:=B\otimes_E P_{\lambda_j}$.
Multiplication in $B$ gives a surjection of complexes
\[
    \pi\colon W:=W_1\Ten\cdots\Ten W_r
           \longrightarrow B\otimes_E P .
\]
On the coefficients of each $f_{\boldsymbol\nu}$, the map $\pi$
acts by multiplication $B^{\otimes_R r}\to B$, identifying the
copies of each Koszul generator. Thus, setting $s:=n+1$ and
$e_s:=e_y$, we have
\[
 \ker\pi=\sum_{j=2}^r\sum_{p=1}^s\eta_{pj}W,\qquad
 \eta_{pj}:=e_p^{(j)}-e_p^{(1)},\qquad
 \Omega:=\prod_{j=2}^r\prod_{p=1}^s\eta_{pj}.
\]
Each $\eta_{pj}$ is a cycle of square zero, so $\Omega$ annihilates
$\ker\pi$. Hence we have a well-defined map back
\[
   B\otimes_E P\longrightarrow W,\qquad
             u\longmapsto\Omega\widetilde u
             \quad\text{where }\pi(\widetilde u)=u .
\]
It raises both degrees by $(r-1)s$. If $\dd u=0$, then
$\dd\widetilde u\in\ker\pi$, so $\dd(\Omega\widetilde u)=0$.

\begin{prop}\label{prop:higher}
Let $r\ge2$ and $\lambda_1,\ldots,\lambda_r\in k$. If the ring
$C$ in \eqref{eq:add} has positive dimension, then for every $i>0$
we have
\[
      \HH_i(M_{\lambda_1}\Lot\cdots\Lot M_{\lambda_r})_i\ne0 ,
\]
where the last subscript denotes internal degree. In particular,
this holds for all $r\ge3$.
\end{prop}
\begin{proof}
Since homology commutes with extension of the ground field, we may
assume $k$ is algebraically closed. By Section~\ref{sec:dg} we
may choose points $(t_j,\lambda_jt_j^2)$ on the corresponding
parabolas, not all zero, such that
\[
         \sum_{j=1}^r t_j=0\qquad\text{and}\qquad
         \sum_{j=1}^r\lambda_jt_j^2=0.
\]
Reordering and rescaling, we may assume $t_1=1$.

We first construct a cycle in $P$. For $m\ge0$ set
\[
    z_m:=\sum_{\nu_1+\cdots+\nu_r=m}
                t_1^{\nu_1}\cdots t_r^{\nu_r} f_{\boldsymbol\nu},
    \qquad\text{with }z_m=0\text{ for }m<0 .
\]
Since $u_j z_m=t_j z_{m-1}$, we have
\[
   \dd_P z_m=\alpha\ell(\boldsymbol t)z_{m-1}
                  +\beta q(\boldsymbol t)z_{m-2}=0 .
\]
Lift $1\otimes z_m$ to $\widetilde z_m\in W$ by replacing
$f_{\boldsymbol\nu}$ in the sum by
$h_{2\nu_1}^{(1)}\otimes\cdots\otimes h_{2\nu_r}^{(r)}$.
Thus $\Omega\widetilde z_m$ is a cycle in $W$ of degree
$2m+(r-1)s$ in both gradings.

To obtain a cycle in the desired degree, fix $i>0$ and choose
$c\in\{s,s+1\}$ such that $i+c$ is even.
Set $a_1:=c$ and $a_j:=s$ for $2\le j\le r$, and project each
$W_j$ onto its brutal truncation $(W_j)_{\ge a_j}$. By
\eqref{eq:matrix} and Proposition~\ref{prop:criterion}, in
homological degree $a_j+\ell$ this truncation has the term
$R(-a_j-\ell)\kk V$ for $\ell\ge0$, with differential
$\Psi_{\lambda_j}$ for $\ell>0$. Thus it is the minimal free
resolution of $M_{\lambda_j}$ shifted up by $a_j$ in both
homological and internal degree.

Take $m=(i+c)/2$. Since $\sum_j a_j=c+(r-1)s$, the image of
$\Omega\widetilde z_m$ has degree $i$ in both gradings after removing
the shifts. Writing $\omega:=e_1\cdots e_n$, we see that the term
\[
       h_{i+c}^{(1)}\otimes\omega^{(2)}h_1^{(2)}
              \otimes\cdots\otimes\omega^{(r)}h_1^{(r)}
\]
survives the projections with coefficient $\pm1$, since $t_1=1$
and it arises only from $\boldsymbol\nu=(m,0,\ldots,0)$ by taking
the first term in each difference.
Thus the resulting cycle cannot be a boundary by minimality.

Finally, for $r\ge3$ we have $\dim(C)\ge r-2>0$.
\end{proof}

When $r=2$, the condition $\dim(C)>0$ amounts to
$\lambda_1+\lambda_2=0$. Suppose now that $D_1$ is exact.
By Proposition~\ref{prop:criterion}, for each $i>0$ we then have
$\Tor_i^R(M_{\lambda_1},M_{\lambda_2})\ne0$ if and only if
$\dim(C)>0$.
In particular, if $\operatorname{char}(k)\ne2$ and
$M:=M_\lambda$ with $\lambda\ne0$, we have
$M\Lot M\simeq M\Ten M$. Taking $r=3$ in
Proposition~\ref{prop:higher} thus gives
\[
       \Tor_i^R(M\Ten M,M)_i\cong\HH_i(M^{[3]})_i\ne0
                       \qquad\text{for every }i>0 .
\]

Thus, when $D_1$ is exact, the passage from $P_\lambda$ to $M_\lambda$
preserves and reflects boundedness of derived tensor products.
It would be interesting to know how generally one can transfer this
behavior from a derived complete intersection to a local ring by
realizing the exterior generators as Koszul cycles.

\subsection{Duality and indecomposability}\label{sec:transpose}

The antipode of Section~\ref{sec:dg} carries $C_\lambda$ to
$C_{-\lambda}$. The same change of sign that appears in the
computation of Tor also occurs upon dualizing over $R$, as we see below.
As usual, we write $(-)^*:=\Hom_R(-,R)$.

\begin{prop}\label{prop:dual}
We have $M_\lambda^*\cong M_{-\lambda}(-1)$.
If $H$ is Gorenstein and $D_1$ is exact, then for each $i>0$
we have $\Ext_R^i(M_\lambda,M_\mu)=0$ if and only if $\lambda\ne\mu$.
If the linear forms $x_i$ defining $K$ and the coefficients $z_I$
of $b$ are together linearly independent over $k$, then the family
$(M_\lambda)_{\lambda\in k}$ consists of indecomposable, pairwise
nonisomorphic $R$-modules, even after forgetting the grading.
\end{prop}
\begin{proof}
We claim $D_{-\lambda}$ is the adjoint of $D_\lambda$. Recall that the reversal map $\operatorname{rev}$ in the proof of
Proposition~\ref{prop:criterion} fixes each $e_i$ and negates $b$.
This suggests considering the perfect $H$-bilinear pairing on $K$
given by
\[
      \langle v,w\rangle:=
      \text{the coefficient of }e_1\cdots e_n\text{ in }\operatorname{rev}(v)w.
\]
For $v$ of exterior degree $\ell$ we have
$\operatorname{rev}(\dd v)=(-1)^{\ell-1}\dd\operatorname{rev}(v)$,
so the derivation rule shows that $\dd$ is self-adjoint. Moreover,
$\operatorname{rev}(b)=-b$, so multiplication by $b$ is skew-adjoint.
Consequently, we have
\begin{equation}\label{eq:adjoint}
     \langle D_\lambda v,w\rangle=\langle v,D_{-\lambda}w\rangle .
\end{equation}

Taking the coefficient of $y$ gives an isomorphism
$M_\lambda^*\to\Hom_H(M_\lambda,H)(-1)$ with inverse
\[
      \varphi\longmapsto
      \big(m\longmapsto\varphi(D_\lambda m)+y\varphi(m)\big).
\]
Indeed, $D_\lambda^2=0$, and under this identification we have
$y\varphi=\varphi\circ D_\lambda$. Thus \eqref{eq:adjoint} gives
$M_\lambda^*\cong M_{-\lambda}(-1)$.

Note that if $H$ is Gorenstein, then so is $R$, and by exactness of the duality and Hom-tensor adjunction, for each
$i>0$ we have
\[
       \Tor_i^R(M_\lambda,M_{-\mu})^*
                 \cong\Ext_R^i(M_\lambda,M_\mu)(-1).
\]
The assertion on Ext now follows from Proposition~\ref{prop:criterion}.

Finally, suppose the $x_i,z_I$ are linearly independent. Let
$f\colon M_\lambda\to M_\mu$ be any $R$-linear map and write
$F:=k\otimes_H f\colon V\to V$. Reducing $fD_\lambda=D_\mu f$
modulo $H_+^2$ and comparing the coefficients of the $x_i$ and
$z_I$ gives
\[
 F\iota_i=\iota_iF\qquad\text{and}\qquad
 \lambda F L_{e_I}=\mu L_{e_I}F\qquad \text{when $|I|=3$}.
\]
For homogeneous $a\in V$, it follows from the derivation rule that
\begin{equation}\label{eq:contraction}
        \iota_i L_a-(-1)^{|a|}L_a\iota_i=L_{\iota_i a}.
\end{equation}
Since $F$ commutes with every contraction, successive applications
of \eqref{eq:contraction} give $\lambda F L_{e_I}=\mu L_{e_I}F$
for all $|I|\le3$, while taking $I=\varnothing$ gives
$(\lambda-\mu)F=0$. Thus if $\lambda\ne\mu$, then $F=0$ and $f$
cannot be an isomorphism.

For indecomposability, take $\mu=\lambda$ and suppose $f^2=f$.
Then $V=\ker F\oplus\im F$, and each summand $W$ satisfies
$\iota_i(W)\subseteq W$ for all $i$. We claim that if $W\ne0$,
then $1\in W$. Indeed, take $0\ne w=\sum_J c_J e_J\in W$ and
choose $I=\{i_1<\cdots<i_t\}$ of maximal cardinality with
$c_I\ne0$. Then we have
\[
           \iota_{i_t}\cdots\iota_{i_1}(w)=c_I\cdot1\in W .
\]
Thus at most one summand is nonzero, and since the decomposition of
$V$ is the reduction of $M_\lambda=\ker f\oplus\im f$ modulo
$H_+$, Nakayama's lemma gives $f=0$ or $f=1$.
\end{proof}

\begin{rem}
Suppose $H$ is Gorenstein and $D_1$ is exact. Duality replaces
$\mu$ by $-\mu$, so the two changes of sign cancel in the
computation of Ext. Thus, in terms of the parabolas of
Section~\ref{sec:dg}, the vanishing criterion for Ext in
Proposition~\ref{prop:dual} amounts to
$C_\lambda\cap C_\mu=\{0\}$. In particular, if
$\operatorname{char}(k)\ne2$ and $M:=M_\lambda$ with $\lambda\ne0$,
then for every $i>0$ we have
\[
        \Ext_R^i(M,M^*)=0\qquad\text{and}\qquad
        \Ext_R^i(M,M)\ne0 .
\]
Thus the examples in Theorem~\ref{thm:negative} remain consistent
with the Auslander--Reiten conjecture \cite{AR}.
\end{rem}

\subsection{Reduction to a level algebra}\label{sec:reduction}
In view of Propositions~\ref{prop:criterion} and~\ref{prop:dual},
to prove Theorem~\ref{thm:negative} it remains to construct a
Tor-persistent standard graded Artinian Gorenstein $k$-algebra $H$
with independent linear forms $x_i,z_I$ satisfying \textup{(A2)}
below. The pairing in \eqref{eq:adjoint} allows us to impose the
Gorenstein condition at the last step.

Recall that a standard graded Artinian $k$-algebra $A$ is
\emph{level} of socle degree $s$ if $\soc(A)=A_s$. In this case
we grade its canonical module $A^\vee:=\Hom_k(A,k)$ by
\[
       (A^\vee)_i:=\Hom_k(A_{s+1-i},k).
\]
Since its minimal generators are dual to the socle of $A$, the
module $A^\vee$ is generated in degree one. Recall that the
\emph{idealization} (or trivial extension) $A\ltimes L$ of a
graded $A$-module $L$ has underlying module $A\oplus L$ and product
\[
             (a,u)(a',u')=(aa',au'+a'u).
\]
Thus $A\ltimes A^\vee$ is standard graded, and the perfect pairings
given by evaluation make it Gorenstein of socle degree $s+1$
(see \cite[Remark~3.1 and Proposition~3.2]{MSS}).

The key observation is that this idealization also preserves the
exactness we seek. Indeed, by \eqref{eq:adjoint}, the action of
$D_1$ on $A^\vee\kk V$ is dual to that of $D_{-1}$ on $A\kk V$.
By Proposition~\ref{prop:criterion}, $D_{-1}$ is exact whenever
$D_1$ is. In characteristic two $D_{-1}=D_1$, so the same pairing makes
$D_1$ self-adjoint. This accounts for conditions \textup{(A1)}
and~\textup{(A2)} below.

To ensure Tor-persistence we first enlarge $A$. More precisely,
starting with the level algebra $A$ we will construct in the ensuing theorem,
for a sufficiently large positive integer $g$ we set
\[
 \Lambda:=A\ltimes A(-1)^{\oplus g}
 \qquad\text{and}\qquad H:=\Lambda\ltimes\Lambda^\vee .
\]
The first idealization adjoins $g$ linear forms whose pairwise
products vanish. Since $\Lambda$ is again level, the second makes
$H$ Gorenstein. The projections $H\twoheadrightarrow\Lambda\twoheadrightarrow A$
split the inclusions $A\subseteq\Lambda\subseteq H$. As we will
see in Section~\ref{lift}, the $g$ linear forms introduced by the idealizations force every
unbounded Betti sequence over $H$ to grow too rapidly for positive
self-Tor to vanish.

To see the role of \textup{(A3)} below, let $J:=\ker(H\to A)$ and let
$F$ be a minimal free resolution of a finite $H$-module. Then
$P:=A\otimes_H F=F/JF$ is a minimal complex over $A$ with the same
ranks, though it may have homology in positive degrees. By
\eqref{eq:Hdecomp} below, ignoring the internal grading we have
$J^2F\cong A^\vee\otimes_A P$. Thus \textup{(A3)} ensures that
if the ranks of $F$ are unbounded, then $J^2F$ has nonzero homology
in infinitely many degrees.

\begin{thm}\label{thm:level}
Let $r\ge18$ and $n\ge3r+1$ be integers. For every field $k$ there
exists a standard graded Artinian $k$-algebra $A$ with $A_0=k$
containing independent linear forms
\[
  \boldsymbol x:=x_1,\ldots,x_n\qquad\text{and}\qquad
  z_I\quad\text{for }I\subseteq\{1,\ldots,n\}\text{ with }|I|=3
\]
such that the following hold.
\begin{enumerate}
\item[\textup{(A1)}] The algebra $A$ is level of socle degree $r$.
\item[\textup{(A2)}] In $K_A(\boldsymbol x)$ the element
$b=\sum_{|I|=3}z_I e_I$ satisfies
\[
                \dd b=0 \qquad \text{and} \qquad \HH(K_A(\boldsymbol x),\dd+L_b)=0 .
\]
\item[\textup{(A3)}] For every nonnegative minimal complex $P$ of
finitely generated free $A$-modules and every $j\ge0$ we have
\[
   \sum_{i=0}^j\dim_k\HH_i(A^\vee\otimes_AP)\ \ge\ \rank_A(P_j) .
\]
\end{enumerate}
\end{thm}

Here $P$ is minimal if its differential maps $P$ into $A_+P$,
and we do not require $P$ to be graded.

Notice that we could not ask $A$ itself to be Gorenstein. Indeed,
in this case we would have $A^\vee\cong A(-1)$, so for a minimal
graded free resolution $P$ of $k$ the only homology of $A^\vee\otimes_A P$
would be $k(-1)$ in degree zero. Thus \textup{(A3)} would give
\[
                 \be_j^A(k)\le1\qquad\text{for every }j\ge0.
\]
This is impossible since the linear independence of the $x_i$
gives $\be_1^A(k)=\dim_k A_1\ge n$.

In Section~\ref{lift} we use Theorem~\ref{thm:level} to prove
Theorem~\ref{thm:betti} and Corollary~\ref{cor:drops} over every
field, and Theorem~\ref{thm:negative} and Corollary~\ref{cor:ci}
when $\operatorname{char}(k)\ne2$. We then prove Theorem~\ref{thm:level} itself
in Sections~\ref{linear}--\ref{general}.

\section{Tor-persistence of the coefficient ring}\label{lift}
Throughout this section we apply Theorem~\ref{thm:level} with $r=18$
and $n=60$. For $r=18$ this is the least permissible $n$ congruent
to $4$ modulo $8$. As we will see in Section~\ref{sec:betti}, this
congruence ensures that the Betti sequence in Theorem~\ref{thm:betti}
begins with its smallest term.

\subsection{Passing from a level algebra to a Gorenstein algebra}\label{sec:regular}
To choose the number $g$ of linear forms to adjoin to $A$ in the
construction of Section~\ref{sec:reduction}, we compare two bounds
on the growth of Betti numbers. The first idealization multiplies
the length of $A$ by $g+1$, and the second doubles it. We will see that every unbounded
Betti sequence over the resulting algebra $H$ grows at least as
fast as $g^j$, while vanishing of positive self-Tor bounds the
growth rate by $\sqrt{\ell_H(H)}$. We therefore choose the least
positive integer $g$ for which $g^2>2(g+1)\dim_k A$. Explicitly,
we set
\[
     g:=2\dim_k A+1,\qquad \Lambda:=A\ltimes A(-1)^{\oplus g},
     \qquad \text{and} \qquad H:=\Lambda\ltimes\Lambda^\vee .
\]
With this choice we have $\ell_H(H)=2(g+1)\dim_k A=g^2-1$.
Since $\Lambda$ is free over $A$, condition \textup{(A2)} continues
to hold over $\Lambda$. Moreover, we have
\[
             \soc(\Lambda)=\soc(A)(-1)^{\oplus g},
\]
so $\Lambda$ is level of socle degree $19$ by \textup{(A1)}.
Thus, by Section~\ref{sec:reduction}, $H$ is standard graded
Artinian Gorenstein of socle degree $20$ and $D_1$ is exact
over $H$. The inclusions $A\subseteq\Lambda\subseteq H$ preserve
the linear independence of the $x_i,z_I$.

Set $Q:=H[y]_{(H_+,y)}$ and $R:=H[y]/(y^2)$ with $\deg(y)=1$.
Then $R$ is standard graded Artinian Gorenstein of socle degree
$21$. By Propositions~\ref{prop:criterion} and~\ref{prop:dual},
the $M_\lambda$ are indecomposable, pairwise nonisomorphic, and satisfy the vanishing criterion of
Theorem~\ref{thm:negative}. If $\operatorname{char}(k)\ne2$, taking
$\lambda=\mu=1$ shows that $R$ is not Tor-persistent. If
$\operatorname{char}(k)=2$, we have $\lambda+\lambda=0$ for every
$\lambda$ and positive self-Tor never vanishes for these modules.
In this case both $H$ and $R$ are Tor-persistent by
Corollary~\ref{cor:two}.

Although the size of $\Psi_\lambda$ is determined by $n$, the
embedding dimension of $R$ depends on the number of variables
adjoined in Section~\ref{general}.

We now give a proof of Tor-persistence of $H$ which works in
arbitrary characteristic. To see how the $g$ new linear forms
affect a minimal free resolution, we filter $H$
by powers of $J:=\ker(H\to A)$. As graded $A$-modules, we have
\begin{equation}\label{eq:Hdecomp}
       H\cong A
       \oplus\underbrace{(A(-1)\oplus A^\vee)^{\oplus g}}_{J/J^2}
       \oplus\underbrace{A^\vee(-1)}_{J^2}.
\end{equation}
Indeed, the only nonzero products among the summands of $J$ pair
each copy of $A(-1)$ with its corresponding dual, so $J^3=0$.
For any complex $P$ of free $H$-modules and $0\le a\le2$,
multiplication induces an isomorphism of complexes
\[
  (J^a/J^{a+1})\otimes_A(P/JP)\xrightarrow{\ \cong\ }J^aP/J^{a+1}P \qquad \text{given by} 
  \quad \bar u\otimes\bar v\longmapsto\overline{uv}.
\]

\subsection{Two bounds on Betti numbers}
We begin with the upper bound imposed by the vanishing of positive
self-Tor, which holds over any Artinian local ring.

\begin{lem}\label{lem:cap}
Let $B$ be an Artinian local ring and $L$ a finitely generated $B$-module such that
$\Tor_i^B(L,L)=0$ for $i>0$. Then, for every $i\ge1$, we have
$\be_i^B(L)\le\sqrt{\ell_B(B)}\,\be_{i-1}^B(L)$.
\end{lem}
\begin{proof}
Set $L_i:=\Omega^i_B(L)$ and $\be_i:=\be_i^B(L)$. Since
$\Tor_1^B(L_{i-1},L_i)\cong\Tor_{2i}^B(L,L)=0$, tensoring the
syzygy sequence with $L_i$ gives
\[
   L_i\otimes_B L_i\hookrightarrow L_i^{\oplus\be_{i-1}}
       \hookrightarrow B^{\oplus\be_{i-1}^2}.
\]
Since $\be_i^2$ is the minimal number of generators of
$L_i\otimes_B L_i$, it is bounded above by the length of the
last term, namely $\ell_B(B)\be_{i-1}^2$.
\end{proof}

For the lower bound we use the fact that the middle quotient
in \eqref{eq:Hdecomp} consists, up to shifts, of $g$ copies of
the sum of the two outer quotients.

\begin{lem}\label{lem:growth}
If $P$ is a minimal free resolution of a finitely generated $H$-module and its
ranks are unbounded, then we have $\liminf_{j\to\infty}g^{-j}\rank_H(P_j)>0$.
\end{lem}
\begin{proof}
Write $h_i(C):=\dim_k\HH_i(C)$ and set
\[
      a_i:=h_i(P/JP)\qquad\text{and}\qquad b_i:=h_i(J^2P).
\]
By \eqref{eq:Hdecomp} and the long exact sequences in homology associated to the
filtration $J^2P\subseteq JP\subseteq P$, for each $i\ge1$ we~have
\[
    g(a_i+b_i)=h_i(JP/J^2P)\le h_i(JP)+b_{i-1}=a_{i+1}+b_{i-1}.
\]
Summing these inequalities, we obtain
\[
      a_j\ge(g-1)\sum_{i=1}^{j-1}(a_i+b_i)-b_0.
\]

By \eqref{eq:Hdecomp}, we have
$J^2P\cong A^\vee\otimes_A(P/JP)$, discounting the internal grading. Since $P/JP$ is a minimal complex
of finitely generated free $A$-modules, it follows from \textup{(A3)} that
\[
      \sum_{i=0}^j b_i\ge\rank_H(P_j).
\]
As the ranks are unbounded, we may choose $N$ such that
\[
      (g-1)\sum_{i=1}^{N-1}b_i>b_0.
\]
Thus, for every $j\ge N$, we have
\[
      a_j\ge1+(g-1)\sum_{i=N}^{j-1}a_i\ge g^{j-N},
\]
where the last inequality follows by induction. Consequently, we have
\[
      \rank_H(P_j)\ge\frac{a_j}{\dim_k A}
                   \ge\frac{g^{j-N}}{\dim_k A}.\qedhere
\]
\end{proof}

\begin{prop}\label{prop:persistent}
The ring $H$ is Tor-persistent.
\end{prop}
\begin{proof}
Suppose otherwise. Passing to a sufficiently high syzygy, we obtain a finitely
generated $H$-module $L$ such
that $\pd_H(L)=\infty$ and $\Tor_i^H(L,L)=0$ for all $i>0$.
The difficulty in applying the preceding lemma directly is that
the Betti numbers $\be_i:=\be_i^H(L)$ could be bounded. To remedy
this, we take the tensor square $P$ of a minimal free resolution
of $L$. By the vanishing of positive self-Tor, this is a minimal
free resolution of $L\otimes_H L$, so by Lemma~\ref{lem:cap} we have
\[
 j+1\le\rank_H(P_j)=\sum_{i=0}^j\be_i\be_{j-i}
      \le(j+1)\be_0^2(g^2-1)^{j/2}.
\]
Thus the ranks are unbounded but $g^{-j}\rank_H(P_j)\to0$,
contradicting Lemma~\ref{lem:growth}.
\end{proof}

Finally, $Q$ is a one-dimensional Gorenstein local ring,
and $Q/(y^2)\cong R$ since $R$ is local. As $Q/(y)\cong H$ is
Tor-persistent and $y$ is regular on $Q$, \cite[Proposition~1.4]{AINSW}
gives Tor-persistence of $Q$. When $\operatorname{char}(k)\ne2$,
the failure of Tor-persistence for $Q/(y^2)$ now completes the
proof of Theorem~\ref{thm:negative} assuming Theorem~\ref{thm:level}.

\begin{rem}\label{rem:constant}
By \cite[Theorem~2.2]{AINSW}, Tor-persistence passes to a regular
quotient if the residue field is algebraically closed and the ambient
ring has no nonzero finitely generated module with constant Betti numbers.
In our construction the minimal exact complex over $H$ given by
$D_1$ stays minimal and exact after the flat local extension
$H\to Q$. Thus all Betti numbers of $Q\otimes_H\cok_H(D_1)$ equal $d$.
\end{rem}

\subsection{A Betti sequence of least period four}\label{sec:betti}
As we will see, the constant Betti numbers in Remark~\ref{rem:constant}
arise by adding four translates of a single nonconstant sequence.
To recover the individual terms, it suffices to keep track of
exterior degree modulo four in the resolution given by $D_1$.

\begin{proof}[Proof of Theorem~\ref{thm:betti}]
Take $H$ as in Section~\ref{sec:regular}. Recall from
Section~\ref{sec:fold} that we have
\[
   K=\bigoplus_{q=0}^3 K_{\bar q},\qquad
   K_{\bar q}=H\kk\V q,\qquad\text{and}\qquad
   \V q=\bigoplus_{\ell\equiv q\bmod 4}\La^\ell k^n .
\]
We place the exterior basis in internal degree zero and for each
$q\in\Z$ set
\[
    N_q:=\cok\big(K_{\overline{q+1}}(-1)
                      \xrightarrow{D_1} K_{\bar q}\big).
\]
Thus $\cok_H(D_1)\cong\bigoplus_{q=0}^3 N_q$. Since $D_1$ is
exact and has linear entries, the minimal graded free resolution
of $N_q$ is
\[
 \cdots\xrightarrow{D_1}K_{\overline{q+2}}(-2)
       \xrightarrow{D_1}K_{\overline{q+1}}(-1)
       \xrightarrow{D_1}K_{\bar q}\longrightarrow N_q\longrightarrow0.
\]
In particular, setting $N:=N_0$, we have
\[
       \Omega_H^4(N)\cong N(-4)
       \qquad\text{and}\qquad
       \be_j^H(N)=\dim_k\V j\quad(j\ge0).
\]

Evaluating $(1+t)^n$ at the fourth roots of unity in $\mathbb C$,
we obtain
\[
 \dim_k\V j=\sum_{\ell\equiv j\bmod 4}\binom n\ell
     =2^{n-2}+2^{n/2-1}\cos\left(\frac{\pi(n-2j)}4\right).
\]
Since $n=60$, the Betti sequence of $N$ repeats the four terms
\[
       2^{58}-2^{29},\qquad 2^{58},\qquad
       2^{58}+2^{29},\qquad 2^{58},
\]
and hence has least period four.

It remains to prove indecomposability. To this end, we lift an
$H$-linear endomorphism of $N$, ignoring the grading, to its
minimal presentation and let
$F$ and $G$ be the induced maps on $\V 0$ and $\V 1$, respectively,
after reduction modulo $H_+$. Comparing coefficients as in the proof
of Proposition~\ref{prop:dual}, we see that
\[
       F\iota_i=\iota_i G\qquad\text{and}\qquad
       F L_{e_I}=L_{e_I}G\qquad \text{when} \quad|I|=3.
\]
For each $i$, we have $\iota_i F(1)=\iota_i^2G(e_i)=0$, so
$F(1)\in\bigcap_i\ker\iota_i=k\cdot1$. Write $F(1)=c\cdot1$ for some $c \in k$.

We prove by induction on $j$ that $F(w)=cw$ for every
$w\in\La^{4j}k^n$. The case $j=0$ follows from $F(1)=c\cdot1$.
Suppose the assertion holds for $j$ and let $v\in\La^{4j+1}k^n$.
Since $\iota_i v\in\La^{4j}k^n$, for each $i$ we have
\[
       \iota_i(G(v)-cv)=F(\iota_i v)-c\iota_i v=0.
\]
Since $G(v)-cv$ belongs to $\V 1\cap k\cdot1=0$, we obtain
$G(v)=cv$. Thus for each $I$ with $|I|=3$ we have
\[
                  F(e_Iv)=e_IG(v)=ce_Iv .
\]
Every exterior monomial of degree $4j+4$ has this form, so the
assertion holds for $j+1$. This proves that $F$ is multiplication
by $c$ on $\V 0$.

Thus every idempotent of $N$ induces either zero or the identity
on $N/H_+N$, proving indecomposability by Nakayama's lemma.

In fact, each $N_q$ is indecomposable. Indeed, we have
$\Omega_H(N_q)\cong N_{q+1}(-1)$ and
$N_q(-1)\cong\im(D_1\colon K_{\bar q}(-1)\to K_{\overline{q-1}})
\subseteq H_+K_{\overline{q-1}}$. Thus $\soc(H)N_q=0$, so $N_q$
has no nonzero free summand. A nontrivial decomposition of any
$N_q$ would therefore induce one of $N_{q+1}$ upon taking syzygies,
and hence one of $N_0$.
\end{proof}

\subsection{Unbounded Betti sequences}\label{sec:unbounded}
To see why the decreases persist upon taking tensor powers over
the ground field, write the four-periodic sequence in
Section~\ref{sec:betti} as the sum of a constant sequence and a
multiple of $1,0,-1,0,\ldots$. The two summands give rise to
distinct simple poles of the Poincar\'e series. Since taking powers
raises the orders of these poles by the same amount, both summands
contribute to the leading term of the Betti numbers.

\begin{proof}[Proof of Corollary~\ref{cor:drops}]
Let $H$ and $N=N_0$ be as in the proof of Theorem~\ref{thm:betti}
and set
\[
          B:=H^{\otimes_k s}\qquad\text{and}\qquad
          T:=N^{\otimes_k s}.
\]
Since we are tensoring over the ground field, the algebra $B$
is standard graded Artinian and Gorenstein.
Let $P$ be the minimal graded free resolution of $N$ over $H$
from Section~\ref{sec:betti} and set $F:=P^{\otimes_k s}$.
By the K\"unneth formula we have $\HH_0(F)\cong T$ and
$\HH_i(F)=0$ for $i>0$. Since $P_j=H(-j)\kk\V j$, for each $i\ge0$
we have
\[
 F_i=\bigoplus_{i_1+\cdots+i_s=i}P_{i_1}\kk\cdots\kk P_{i_s}
 \cong B(-i)\kk
     \bigoplus_{i_1+\cdots+i_s=i}
     \big(\V{i_1}\kk\cdots\kk\V{i_s}\big).
\]
It follows that each differential $F_i\to F_{i-1}$ has entries
in $B_1$, so $F$ is a minimal linear free resolution of $T$ over $B$.

Set $a:=2^{58}$ and $b:=2^{29}$. Taking ranks and using the
computation in Section~\ref{sec:betti}, we obtain
\[
    \sum_{i\ge0}\be_i^B(T)t^i
      =\left(\sum_{i\ge0}\be_i^H(N)t^i\right)^s
      =\left(\frac{a}{1-t}-\frac{b}{1+t^2}\right)^s .
\]
In the binomial expansion each mixed term has poles of order at
most $s-1$, so its coefficients are $O(i^{s-2})$ by partial
fractions. The coefficient of $t^i$ in the first pure term is
$a^s\binom{i+s-1}{s-1}$, while in the second it vanishes for odd $i$
and equals $(-b)^s(-1)^{i/2}\binom{i/2+s-1}{s-1}$ for even $i$.
Thus we have
\[
   \be_i^B(T)=\frac{i^{s-1}}{(s-1)!}
      \left(a^s+\frac{(-b)^s}{2^{s-1}}\cos\frac{\pi i}{2}\right)
      +O(i^{s-2}).
\]
Writing $\delta:=(-b)^s/2^{s-1}$, the four limits of
$(s-1)!\be_i^B(T)/i^{s-1}$ along the residue classes modulo four are
\[
          a^s+\delta,\qquad a^s,\qquad a^s-\delta,\qquad \text{and} \qquad a^s .
\]
Since $0<|\delta|<a^s$, we obtain exactly three distinct limits,
all positive. In particular, $T$ has complexity $s$ and its
Betti numbers tend to infinity.
Writing $a_0,a_1,a_2,a_3$ for these four limits in order, for
$i\to\infty$ with $i\equiv q\bmod4$ we have
\[
 \frac{(s-1)!(\be_{i+1}^B(T)-\be_i^B(T))}{i^{s-1}}\longrightarrow a_{q+1}-a_q
 \qquad\text{and}\qquad
 \frac{\be_{i+1}^B(T)}{\be_i^B(T)}\longrightarrow\frac{a_{q+1}}{a_q},
\]
with indices modulo four. The four differences are
$-\delta,-\delta,\delta,\delta$, so the decreases are unbounded
and the ratios have subsequential limits on both sides of one.

It remains to prove indecomposability.
Recall from the proof of Theorem~\ref{thm:betti} that each endomorphism of
$N$ induces a scalar on $N/H_+N$. Thus $E:=\End_H(N)$ admits a
surjection $E\to k$ with nilpotent kernel $J$, since a product
of $h$ elements of $J$ sends $N$ into $H_+^hN$. We have
\[
                     \End_B(T)\cong E^{\otimes_k s}.
\]
Indeed, in $\End_k(T)=\End_k(N)^{\otimes_k s}$, commuting with
the action of $H$ in one factor requires that factor to lie in
$E$, as one sees by choosing a basis in the remaining factors.
Imposing this condition in every factor gives the isomorphism.
The kernel of $E^{\otimes_k s}\to k$ is the sum of the ideals
obtained by placing $J$ in one factor. These ideals commute and
are nilpotent, so their sum is nilpotent. Thus $\End_B(T)$ is
local and $T$ is indecomposable.
\end{proof}

\subsection{Complete intersection dimension and tensor squares}\label{sec:ci}

For a nonzero finitely generated module $L$ over a local ring $R$, recall that
\[
    \CI_R(L):=\inf\{\,\pd_Q(R'\otimes_R L)-\pd_Q(R')\,\}\ge0
\]
by \cite[1.1--1.2, Theorem~1.4]{AGP}. The infimum runs over
\emph{quasi-deformations} $R\to R'\leftarrow Q$, diagrams of local
homomorphisms of Noetherian local rings with $R\to R'$ flat and
$Q\to R'$ a surjection defined by a $Q$-regular sequence.

To prove Corollary~\ref{cor:ci} we return to the antipode. The
point is that the cohomology operators associated to a
quasi-deformation all have degree two, so that negating them
preserves every homogeneous ideal. As in Section~\ref{sec:dg},
we will see the antipode arise upon setting the diagonal
operators equal to zero.

\begin{prop}\label{prop:cisquare}
Let $L$ be a nonzero finitely generated module over a commutative Noetherian
local ring $R$. If $\Tor_i^R(L,L)=0$ for all $i>0$ and
$\CI_R(L\Ten L)<\infty$, then we have $\pd_R(L)<\infty$.
\end{prop}
\begin{proof}
Choose a quasi-deformation $R\to R'\leftarrow Q$ such that, for
$L':=R'\otimes_R L$, we have $\pd_Q(L'\otimes_{R'} L')<\infty$.
Let $\ell$ be the residue field of $R'$ and let $f_1,\ldots,f_c$
be a regular sequence generating the kernel of $Q\to R'$.
Write $\mathcal S:=\ell[\chi_1,\ldots,\chi_c]$ for the polynomial
ring of degree-two cohomology operators associated to this
sequence and set $\mathcal E:=\Ext_{R'}^*(L',\ell)$.

By flat base change and the vanishing of positive self-Tor, the
tensor square of a minimal free resolution of $L'$ minimally resolves
$L'\otimes_{R'}L'$. We thus have
\[
       \Ext_{R'}^*(L'\otimes_{R'}L',\ell)
           \cong\mathcal E\otimes_\ell\mathcal E,
\]
where the right side carries the diagonal action
\begin{equation}\label{eq:diagonalaction}
       \chi_j\longmapsto\chi_j\otimes 1+1\otimes\chi_j.
\end{equation}
To see this, lift the differential of the resolution of $L'$ to
$\widetilde d$ over $Q$ and write $\widetilde d^{\,2}=\sum_j f_j\widetilde t_j$.
Let $\sigma$ act by $(-1)^i$ in homological degree $i$. Since
$\sigma\widetilde d=-\widetilde d\sigma$, the mixed terms
cancel, so in ordinary matrix notation we have
\[
  (\widetilde d\otimes1+\sigma\otimes\widetilde d)^2
      =\sum_j f_j\big(\widetilde t_j\otimes1+1\otimes\widetilde t_j\big).
\]
This gives \eqref{eq:diagonalaction} without assuming
$\pd_Q(L')<\infty$ (compare with \cite[Remark~6.2]{IPS}).

Since $\pd_Q(L'\otimes_{R'}L')<\infty$, we see by \cite[2.4]{AINSW}
that $\mathcal E\otimes_\ell\mathcal E$ is finite over $\mathcal S$.
Extend a nonzero linear functional $\varepsilon\colon\mathcal E^0\to\ell$
by zero in positive degrees. By \eqref{eq:diagonalaction},
$1\otimes\varepsilon\colon\mathcal E\otimes_\ell\mathcal E\to\mathcal E$
is an $\mathcal S$-linear surjection, so $\mathcal E$ is also finite
over $\mathcal S$.

Fix a homogeneous generator $x$ of $\mathcal E$. To see that
the cyclic module it generates is finite-dimensional, set
$I:=\operatorname{ann}_{\mathcal S}(x)$ and $B:=\mathcal S/I$.
Up to shift, $B\otimes_\ell B$ is an $\mathcal S$-submodule of
$\mathcal E\otimes_\ell\mathcal E$, so it too is finitely generated
over $\mathcal S$.

Let $\nu$ denote the antipode of $\mathcal S$ given by
$\nu(\chi_j)=-\chi_j$. Modulo the diagonal operators in
\eqref{eq:diagonalaction} we have
$1\otimes\bar\chi_j=-\bar\chi_j\otimes1$. Thus we obtain an isomorphism
\[
       \frac{B\otimes_\ell B}{\mathcal S_+(B\otimes_\ell B)}
          \xrightarrow{\ \cong\ }\frac{\mathcal S}{I+\nu(I)}=B,
       \qquad [\bar f\otimes\bar g]\longmapsto\overline{f\nu(g)},
\]
with inverse induced by $f\mapsto\bar f\otimes1$. Here $\nu(I)=I$
since $I$ is homogeneous and all the operators have degree two.

By finite generation, the quotient on the left is finite-dimensional,
so the same holds for $B$ over $\ell$. Applying this
to each homogeneous generator shows that $\mathcal E$ is
finite-dimensional over $\ell$, so $\pd_{R'}(L')<\infty$.
Faithful flatness now gives $\pd_R(L)<\infty$.
\end{proof}

For the parabola of Section~\ref{sec:dg}, the homogeneous ideal
$I=(v-\lambda u^2)$ satisfies
$\nu(I)=(v+\lambda u^2)$. Thus, if
$\operatorname{char}(k)\ne2$ and $\lambda\ne0$, we have
\[
       \frac{k[u,v]}{I+\nu(I)}\cong k[u]/(u^2),
\]
recovering the computation in \eqref{eq:add} for the tensor square
of $P_\lambda$.

\begin{proof}[Proof of Corollary~\ref{cor:ci}]
Recall that $Q=H[y]_{(H_+,y)}$. Assume $\operatorname{char}(k)\ne2$,
fix $\lambda\ne0$, and set $M:=M_\lambda$. By
Proposition~\ref{prop:criterion} we have $\Psi_\lambda^2=y^2I$, so
$\Psi_\lambda$ is injective over $Q$ with cokernel annihilated by
$y^2$, hence isomorphic to $M$. Since $M\ne0$ is annihilated by a
regular element, we have $\pd_Q(M)=1=\pd_Q(R)$. Thus the quasi-deformation $R\xrightarrow{\,=\,}R\leftarrow Q$ gives
$\CI_R(M)=0$. Now $\CI_R(M\Ten M)=\infty$ by
Proposition~\ref{prop:cisquare}, since $\pd_R(M)=\infty$ and
$\Tor_i^R(M,M)=0$ for every $i>0$ by Theorem~\ref{thm:negative}.
\end{proof}

\section{Exactness below the last degree}\label{linear}

We now return to the proof of Theorem~\ref{thm:level}. Fix $r\ge18$
and $n\ge3r+1$. Our first step toward \textup{(A2)} is to construct
a standard graded Artinian level algebra $S$ of socle degree $r$
with independent linear forms $x_i,z_I$ for which $b$ is a cycle
and $D_1=\dd+L_b$ is exact in coefficient degrees less than $r$.

In Example~\ref{ex:triple} the cohomology is concentrated in
coefficient degree one. By repeating this construction on $r$ disjoint
triples we can arrange for cohomology to occur only in degree $r$.
Since $n\ge3r+1$, an unused exterior generator will allow us to
pass from one arrangement of triples to another. To obtain exactness
in degree $r$ as well, we will adjoin generators in degree $r-1$
and prescribe their products with $S_1$.

Recall from Section~\ref{sec:fold} that $V=\La k^n$ and
$\V q=\bigoplus_{\ell\equiv q\bmod4}\La^\ell k^n$. We set
\[
    \U:=\operatorname{span}_k\{\iota_i,L_{e_I}\mid 1\le i\le n,\
              |I|=3\}\subseteq\End_k(V).
\]
Applying the indicated operators to $1$ and then to the $e_i$
shows that they are linearly independent. For a standard graded
$k$-algebra $S$ and linear forms $x_i,z_I$ in $S$, we write
$D$ for the operator $D_1$ on $S\kk V$. We thus have
\[
       D=\sum_i x_i\otimes\iota_i+\sum_{|I|=3}z_I\otimes L_{e_I}
                 \qquad\text{in }S_1\kk\U .
\]
As $D^2=L_{\dd b}$, we have $D^2=0$ if and only if $b$ is a cycle.
In this case, for any graded $S$-module $T$, the complex
$(T\kk V,D)$ has terms $T_j\kk V$ in coefficient degree $j$.

In view of \textup{(A1)} and \textup{(A2)}, we call a finitely
generated graded $S$-module $T$ \emph{admissible} if it is
concentrated in degrees $0$ through $r$ and satisfies
\[
   \soc_S(T)=T_r\qquad\text{and}\qquad
   \HH^j(T\kk V,D)=0\quad\text{for every }j<r .
\]
Writing $T_{\le b}:=T/\bigoplus_{i>b}T_i$ and $T(-h)_i:=T_{i-h}$,
we see that if $T$ is admissible, then so is $T_{\le r-h}(-h)$ for
$0\le h\le r$. Indeed, truncating at degree $r-h$ preserves exactness
below degree $r-h$ and leaves multiplication by $S_1$ unchanged there.
Since $S_+=(S_1)$, no new socle elements occur below degree $r-h$.

\subsection{A calculation on three generators}\label{sec:triples}
As in Example~\ref{ex:triple}, we set
\[
 B_1:=k[X_1,X_2,X_3]/(X_1,X_2,X_3)^2
 \qquad\text{and}\qquad
 Y:=X_1(\iota_1+L_{e_1e_2e_3})+X_2\iota_2+X_3\iota_3 .
\]
For $j$ disjoint ordered triples $I_\ell=(i_{\ell1},i_{\ell2},i_{\ell3})$
of distinct indices, let $B_j:=B_1^{\otimes_k j}$ and write $X_{\ell a}$
for $X_a$ in the $\ell$th factor. Repeating the construction on
each triple, we obtain the operator on $B_j\kk V$ given by
\[
 Y_j:=\sum_{\ell=1}^j\left(\sum_{a=1}^3 X_{\ell a}\iota_{i_{\ell a}}
          +X_{\ell1}L_{e_{i_{\ell1}}e_{i_{\ell2}}e_{i_{\ell3}}}\right),
\]
and we set $B_0:=k$ and $Y_0:=0$. Since the summands indexed by $\ell$
square to zero and distinct summands anticommute, we have $Y_j^2=0$.
Moreover, we claim that
\begin{equation}\label{ev:triples}
  \soc(B_j)=(B_j)_j\qquad\text{and}\qquad
  \HH^h(B_j\kk V,Y_j)=0\quad\text{for every }h<j .
\end{equation}
Indeed, a monomial belongs to the socle precisely when it has
positive degree in each tensor factor. For the second assertion,
the case $j=1$ follows from Example~\ref{ex:triple}, since the
remaining exterior generators contribute a factor of $\La k^{n-3}$.

Suppose $j>1$. Separating the last triple, we obtain a double
complex with two rows indexed by the coefficient degree in the
last factor of $B_j$. On
\[
 (B_{j-1}\kk\La k^{3(j-1)})\kk(B_1\kk\La k^3)\kk\La k^{n-3j}
\]
the vertical differential sends $\alpha\otimes\beta\otimes\eta$ to
$(-1)^{|\alpha|}\alpha\otimes Y(\beta)\otimes\eta$ for $\alpha$
homogeneous of exterior degree $|\alpha|$. Since the restriction
$Y^0\colon\La k^3\to (B_1)_1\kk\La k^3$ is injective, vertical
cohomology is concentrated in row one. There we obtain the complex
on the first $j-1$ triples tensored over $k$ with
$\cok(Y^0)\kk\La k^{n-3j}$, and the claim follows by induction.

Although $Y_r$ has the desired exactness, many of its coefficients
vanish or coincide. To obtain independent coefficients, we construct
a single algebra admitting a quotient of the above form for each
arrangement of the triples.

\begin{lem}\label{seed}
There exists a standard graded admissible $k$-algebra $S$ with
linearly independent forms $x_i,z_I$ such that $D^2=0$. For each
arrangement of $r$ disjoint ordered triples there is a graded
surjection $S\twoheadrightarrow B_r$ carrying $D$ to the
corresponding operator $Y_r$.
\end{lem}
\begin{proof}
We begin with $B_r$ for one arrangement. Suppose we have constructed
an admissible algebra $S'$ admitting a graded surjection
$\pi\colon S'\twoheadrightarrow B_r$ for this arrangement, and
consider a second arrangement differing from it in a single triple.
Augmenting the corresponding factor of $B_r$ gives a map
$\varepsilon\colon B_r\to B_{r-1}$ under which the two operators
agree. Thus, taking the fiber product with respect to
$\varepsilon\pi$ and $\varepsilon$, we obtain a square-zero operator on
\[
                     S'':=S'\times_{B_{r-1}}B_r .
\]
The projection onto $S'$ gives an exact sequence
\[
    0\longrightarrow B_{r-1}(-1)^{\oplus3}\longrightarrow S''
               \longrightarrow S'\longrightarrow0 ,
\]
where on the kernel the operator is induced by the unchanged
triples. Since the kernel is generated in degree one and $S'$ is
standard graded, so is $S''$. Moreover, the kernel is admissible
by \eqref{ev:triples}, so the long exact sequence in cohomology
gives exactness below degree $r$. Any socle element of $S''$ of
degree less than $r$ would map to zero in $S'$ and hence belong
to the socle of the kernel. Thus $S''$ is admissible.

Both projections are surjective, so we retain all the previous
quotients. Since $n\ge3r+1$, we may exchange any index in a triple
with an unused index. Three such exchanges suffice to interchange
any two indices in the triples. Thus we can pass from any arrangement
to any other, changing only one triple at a time. As there are
finitely many arrangements, this gives the desired algebra $S$.

To see that the coefficients are independent, consider the map
\[
       \kappa\colon\Hom_k(S_1,k)\longrightarrow\U
       \qquad\text{given by}\qquad
       \xi\longmapsto(\xi\otimes1_{\U})(D).
\]
For an ordered triple $(i,j,\ell)$, the coefficient functionals
of $X_2$ and $X_1$ in the corresponding factor of $B_r$ give
$\iota_j$ and $\iota_i+L_{e_ie_je_\ell}$ in the image of $\kappa$,
respectively. Varying the triple gives every contraction and hence
also every $L_{e_I}$ with $|I|=3$. Thus $\kappa$ is surjective,
which is equivalent to the asserted independence.
\end{proof}

Augmenting all but $j$ of the factors of $B_r$ gives a quotient
$S\twoheadrightarrow B_j$. Thus for $0\le j<r$ we obtain
admissible cyclic $S$-modules
\[
      E_j:=B_j(-(r-j))\qquad\text{with}\qquad H_{E_j}(t)=t^{r-j}(1+3t)^j ,
\]
where $H_T(t):=\sum_i(\dim_k T_i)t^i$ denotes the Hilbert series. The $S$-module structure
depends on the choice of triples, but the Hilbert series is the
same for every choice.

\subsection{The connecting maps}\label{sec:prod}
To obtain exactness in degree $r$ we must supply a preimage for
each cohomology class in that degree. Each generator we adjoin
in degree $r-1$, however, contributes an entire copy of $V$.
To avoid introducing cohomology in degree $r-1$, the images of
its basis elements must be linearly independent modulo the
boundaries already present.

Our choice of modules is also motivated by \textup{(A3)}. In
Section~\ref{general} we will construct an ideal $I$ of $A$ such
that $A/I$ is an extension of $U$ by $Z$, while
$I\cong(U\oplus Z)(-1)$. The point is that, after dualizing and
tensoring with a complex of free modules, the extension contributes
at most as much homology in each degree as the direct sum. Taking
$Z$ to be a direct sum of copies of $k$ up to shift will then give
the desired bound on the ranks of a minimal complex.

To this end, let $T$ be an admissible $S$-module and set
$U:=T_{\le r-1}$ and $p:=p(T):=\dim_k T_r$. For an integer $a>p$
we set
\begin{equation}\label{ev:package}
  P:=P(T,a):=T\oplus U(-1)\oplus k(-r)^{\oplus(a-p)}
  \qquad\text{and}\qquad Z:=k(-(r-1))^{\oplus a}.
\end{equation}
Thus $T_r\oplus k(-r)^{\oplus(a-p)}\cong Z(-1)$, and $P$ is
admissible. To adjoin the generators of $Z$, we prescribe a
$k$-linear map $\phi\colon S_1\kk Z\to P_r$. On the graded vector
space $P':=P\oplus Z$ we let $s\in S_1$ act by
\[
                s(x,w):=(sx+\phi(s\otimes w),0).
\]
Since $S_+P_r=0$, any such $\phi$ defines an extension
$0\to P\to P'\to Z\to0$ of graded $S$-modules.

We index the four strands of $P'\kk V$ by their exterior degree
modulo four in coefficient degree $r-1$. Thus the term of strand
$q$ in coefficient degree $j$ is $P'_j\kk\V{q+r-1-j}$. We denote
its cohomology by $\HH_q^j(P')$ and set
\[
      G_q(P):=\cok\big(P_{r-1}\kk\V q\xrightarrow{D}
                        P_r\kk\V{q-1}\big).
\]
We use the same notation for any admissible module. Since $P$ is
admissible and the differential on $Z\kk V$ is zero, the only
possible cohomology of $P'\kk V$ occurs in the last two degrees.
On each strand the long exact sequence gives
\[
 0\longrightarrow\HH_q^{r-1}(P')\longrightarrow Z\kk\V q
 \xrightarrow{\ \Theta_q\ }G_q(P)\longrightarrow\HH_q^r(P')
 \longrightarrow0 .
\]
Fixing a basis of $Z$, we seek a single $\phi$ for which the map
\begin{equation}\label{ev:conn}
   \Theta:=\bigoplus_{q=0}^3\Theta_q\colon
   V^{\oplus a}\longrightarrow G(P):=\bigoplus_{q=0}^3G_q(P)
\end{equation}
is an isomorphism. We give $G_q(P)$ degree $q$ modulo four,
although its representatives have exterior degree $q-1$ modulo four.

For each basis element $w$ of $Z$, set $\phi_w(s):=\phi(s\otimes w)$.
Applying $D$ to the lift $(0,w)\otimes v$ of $w\otimes v$, for
$v\in\V q$ we obtain
\[
       \Theta_q(w\otimes v)=[\zeta_w(v)]
       \qquad\text{where}\qquad
       \zeta_w:=(\phi_w\otimes1_{\U})(D)\in P_r\kk\U .
\]
Under the identification $\Hom_k(S_1,P_r)\cong P_r\kk\Hom_k(S_1,k)$,
the map $\phi_w\mapsto\zeta_w$ is $1_{P_r}\otimes\kappa$, and hence
is surjective by the proof of Lemma~\ref{seed}. Thus the possible
columns of $\Theta$ are precisely the maps
\[
       \gamma\colon V\longrightarrow G(P),\qquad
       v\longmapsto[\zeta(v)]\qquad\text{with}\qquad \zeta\in P_r\kk\U .
\]
We denote the space of these columns by $\Cols(P)$. We may choose
the tensors independently for each column and each direct summand
of $P$, but the same tensor determines the values of a given entry
on all four strands.

For $L\subseteq\V q$, let $\Cols(P)L$ denote the span of the
$\gamma(v)$ with $\gamma\in\Cols(P)$ and $v\in L$. With the same
convention for $\U L$, we have
\begin{equation}\label{ev:values}
 \Cols(P)L=\im\big(P_r\kk(\U L)\longrightarrow G_q(P)\big)
 \qquad\text{and}\qquad \Cols(P)\V q=G_q(P).
\end{equation}
Indeed, $\U\V q=\V{q-1}$ since $e_I=\iota_i(e_ie_I)$ whenever
$i\notin I$, while $e_1\cdots e_n=L_{e_1e_2e_3}(e_4\cdots e_n)$.

\subsection{Making the four maps square}\label{sec:multiple}
Since $D$ preserves the sum of the coefficient and exterior degrees modulo
four, the four Euler characteristics of the complex on $P'$ are the
coefficients modulo $t^4-1$ of
\[
    (1+t)^nH_{P'}(-t)=(1+t)^n(1-t)\big(H_U(-t)+a(-t)^{r-1}\big).
\]
Indeed, by \eqref{ev:conn}, the coefficient in residue class $r-1+q$ is
$(-1)^{r-1}(a\dim_k\V q-\dim_k G_q(P))$. Thus all four maps are
square precisely when this polynomial vanishes at the fourth roots of unity
in $\mathbb C$. It already vanishes at $1$ and $-1$. Since
$H_U(t)=H_T(t)-pt^r$, evaluating at $-\ii$ and taking conjugates gives
the single condition
\begin{equation}\label{ev:bal}
      \rho(T)+\ii\eta(T):=\ii^{-r}H_T(\ii)-p=\ii a .
\end{equation}
This calculation involves only integer dimensions. In particular, applying
it to the four exact strands in \textup{(A2)} gives
\[
             (1+t)^nH_A(-t)\equiv0\pmod{t^4-1}.
\]
Thus \textup{(A2)} alone forces $(1+t)(1+t^2)$ to divide $H_A(t)$ in
every characteristic.

We call $(T,a)$ \emph{balanced} if $a>p(T)$ and \eqref{ev:bal} holds, and we note that balanced pairs add by direct sum.
Our first aim is to find a balanced pair $(T_0,c)$ with $(T_0)_0=0$
and $c>2p(T_0)$. The condition $(T_0)_0=0$ allows us to take arbitrary
direct sums of copies of $T_0$ without enlarging the degree-zero
part of our algebra, and we make use of the stronger inequality in
Section~\ref{sec:degreecount}.

For $E_j$ we have $\rho(E_j)+\ii\eta(E_j)=(3-\ii)^j-3^j$. In particular,
successive multiplication by $3-\ii$ gives
\[
\begin{array}{c|r|r|r}
 j&\rho(E_j)&\eta(E_j)&p(E_j)\\ \hline
 2&-1&-6&9\\
 16&-849473&90660864&43046721\\
 17&88112445&229785344&129140163
\end{array}
\]
Choose positive integers $m_{16},m_{17}$ such that
$m_{16}\rho(E_{16})+m_{17}\rho(E_{17})=0$, and set
\begin{equation}\label{ev:T0}
     T_0:=E_{16}^{\oplus m_{16}}\oplus E_{17}^{\oplus m_{17}}
       \qquad\text{and}\qquad c:=\eta(T_0).
\end{equation}
Since $m_{16}>100m_{17}$, the table gives $c>2p(T_0)$, and we also have that both summands are generated in positive degrees since $r\ge18$.

We can now enlarge any admissible $M$ to a balanced pair. Indeed, choose
$s\ge0$ such that $e:=\rho(M)+s\rho(E_{17})\ge0$. Since $\rho(E_2)=-1$,
for each $\ell\ge0$ the module
\[
     T:=M\oplus E_{17}^{\oplus s}\oplus E_2^{\oplus e}
                           \oplus T_0^{\oplus\ell}
\]
satisfies $\rho(T)=0$. Increasing $\ell$ by one increases $\eta(T)-p(T)$
by $c-p(T_0)>0$, and thus for $\ell$ sufficiently large we may take
$a=\eta(T)>p(T)$.

In Section~\ref{count} we will reduce a dimension estimate for
arbitrary subspaces of $\V q$ to one for sums of exterior powers.
To make the estimate invariant under permutations of the exterior
generators, we sum the pair $(T_0,c)$ over all permutations of the
exterior indices, retaining repetitions. Denote the resulting
pair by $(T_*,d_*)$, so that $d_*=n!\,c$, and set
\[
      P_*:=P(T_*,d_*),\qquad W:=G(P_*),\qquad W_q:=G_q(P_*),
      \qquad\text{and}\qquad \Aux:=\Cols(P_*).
\]

\section{The dimension inequality}\label{count}

By Section~\ref{sec:multiple} we have $\dim_k W_q=d_*\dim_k\V q$
for each $q$. A necessary condition for the existence of an
isomorphism $V^{\oplus d_*}\to W$ with columns in $\Aux$ is that,
for every subspace $L\subseteq\V q$, we have
\[
                        \dim_k\Aux L\ge d_*\dim_k L .
\]
Indeed, the restriction of such an isomorphism to $L^{\oplus d_*}$
would be injective with image contained in $\Aux L$.

The purpose of this section is to prove Proposition~\ref{strict}, which establishes a somewhat stronger
assertion. 

\begin{prop}\label{strict}
Over any extension field of $k$, with dimensions taken over that
field, we have
\[
                \dim\Aux L>d_*\dim L\qquad \text{where} \qquad 0\ne L\subsetneq\V q.
\]
\end{prop}

In Section~\ref{completion} we will exploit the strictness
of the inequality twice, first to allow $L$ to vary in a dimension
count and then to rule out proper nonzero invariant subspaces.

Recall that $T_0$ in \eqref{ev:T0} is a sum of $m_{16}$ copies of
$E_{16}$ and $m_{17}$ copies of $E_{17}$, with $c>2p(T_0)$. Each
$E_j$ contributes both $E_j$ and its shifted truncation to
$P(T_0,c)$ in \eqref{ev:package}. The relations defining $G(E_j)$
are homogeneous in exterior degree, a property we may lose upon
truncating. To obtain a lower bound we will replace each shifted
truncation by a direct sum of the $E_h$ with $h<j$.

\subsection{The shifted truncation}
For a fixed arrangement of $j$ ordered triples with $j<r$, let $E_h$ be
obtained by retaining the first $h$ triples, and set
$E'_h:=(E_h)_{\le r-1}(-1)$. In particular, $E_0=k(-r)$ and $E'_0=0$.
Recall from \eqref{ev:values} that for an admissible module $M$ we have
\[
      \Cols(M)L=\im\big(M_r\kk(\U L)\longrightarrow G_q(M)\big).
\]

\begin{lem}\label{ev:trunc}
For $j\ge1$ and $L\subseteq\V q$ we have
\[
      \dim\Cols(E'_j)L\ \ge\
           \sum_{h=0}^{j-1}3^{j-1-h}\dim\Cols(E_h)L ,
\]
with equality when $L=\V q$.
\end{lem}
\begin{proof}
Augmenting the last factor of $B_j$ gives an exact sequence
of graded $S$-modules
\[
  0\longrightarrow (E'_{j-1})^{\oplus3}\longrightarrow E'_j
       \longrightarrow E_{j-1}\longrightarrow0 .
\]
Indeed, in $(B_j)_{\le j-1}$ the terms of degree zero in the last
factor give the quotient $B_{j-1}$. Those of degree one give
three copies of $(B_{j-1})_{\le j-2}(-1)$, one for each of the three
variables in that factor. Shifting by $r-j+1$ gives the assertion.

As the three modules are admissible, cohomology on strand $q$
is concentrated in degree $r$. Thus we obtain a short exact sequence
\[
 0\longrightarrow G_q(E'_{j-1})^{\oplus3}\longrightarrow G_q(E'_j)
    \longrightarrow G_q(E_{j-1})\longrightarrow0 .
\]
By \eqref{ev:values}, the image of $\Cols(E'_j)L$ in $G_q(E_{j-1})$
is $\Cols(E_{j-1})L$ and the kernel of this restriction contains
$(\Cols(E'_{j-1})L)^{\oplus3}$. Hence we have
\[
   \dim\Cols(E'_j)L\ge
        3\dim\Cols(E'_{j-1})L+\dim\Cols(E_{j-1})L .
\]
For $L=\V q$ these spaces are the full cokernels, so equality holds, and the result follows by induction.
\end{proof}

Let $\widehat P$ be obtained from $P(T_0,c)$ by replacing each
$E'_j$ by $\bigoplus_{h=0}^{j-1}E_h^{\oplus 3^{j-1-h}}$.
As in Section~\ref{sec:multiple}, sum over all permutations of the
exterior indices to obtain $\widehat P_*$, and set
$\widehat{\Aux}:=\Cols(\widehat P_*)$. By Lemma~\ref{ev:trunc} we have
\[
 \dim\Aux L\ge\dim\widehat{\Aux}L
 \qquad\text{and}\qquad
 \dim\widehat{\Aux}\V q=d_*\dim\V q .
\]
Thus it suffices to prove Proposition~\ref{strict} for $\widehat{\Aux}$.

\subsection{Reduction to sums of exterior powers}
We may pass to the algebraic closure of any extension field, since
extending scalars preserves dimensions of images. Write $V_i:=\La^i k^n$.
We first examine the relations on one triple. Set
\[
 \mathcal Q:=\cok\big(Y^0\colon\La k^3\longrightarrow (B_1)_1\kk\La k^3\big).
\]
On positive exterior degrees only the contractions act, while
$Y^0(1)=X_1e_{123}$. Thus the image is homogeneous in exterior
degree and is preserved by simultaneously scaling $e_a$ and $X_a$
by the same nonzero scalar for each $a$. Indeed, for a nonempty
subset $I$ of the triple, each term of $Y^0(e_I)$ is multiplied
by the product of the scalars indexed by $I$.

In each basis tensor of $(E_h)_{r-1}$ with $h>0$, precisely one
of the $h$ factors has degree zero, and only this factor
contributes to the differential. Taking the quotient by the relations
on the individual triples thus gives
\[
              G(E_h)\cong \mathcal Q^{\otimes_k h}\kk\La k^{n-3h}.
\]
In particular, independent scalings of the $e_i$ induce
automorphisms of this quotient upon scaling $X_{\ell a}$ by
the scalar used for $e_{i_{\ell a}}$.

Fix $q$ and set $\delta(L):=\dim\widehat{\Aux}L-d_*\dim L$
for $L\subseteq\V q$. We have $\delta(gL)=\delta(L)$ for every
diagonal scaling or permutation $g$ of the exterior generators.
Indeed, $g(\U L)=\U(gL)$, so for scalings the assertion follows
from \eqref{ev:values} and the preceding description of $G(E_h)$.
For an arrangement $\tau$ of $h$ disjoint ordered triples, write
$Y_h^\tau$ for the corresponding operator on $B_h\kk V$. If $g$
is a permutation of the exterior indices, then we have
\[
                 (1\otimes g)Y_h^\tau=Y_h^{g\tau}(1\otimes g).
\]
Thus $1\otimes g$ identifies the corresponding cokernels and carries
the image in \eqref{ev:values} for $L$ to that for $gL$. Since we
summed over all permutations in forming $\widehat P_*$, we obtain
$\delta(gL)=\delta(L)$. This argument requires no action of the
symmetric group on $S$.

Suppose the strict inequality fails for $\widehat{\Aux}$. Since $\delta(0)=\delta(\V q)=0$,
we may choose a nonzero minimizer $L$ of least dimension, and it
is proper. For $M=gL$, the dimension formula gives
\[
 0\ge \delta(L)+\delta(M)-\delta(L+M)-\delta(L\cap M)
   =\dim\frac{\widehat{\Aux}L\cap\widehat{\Aux}M}
                   {\widehat{\Aux}(L\cap M)}\ge0.
\]
Here we used that $\widehat{\Aux}(L+M)=\widehat{\Aux}L+\widehat{\Aux}M$.
Thus $L\cap M$ is also a minimizer, and if $M\ne L$, we obtain
$L\cap M=0$ and hence $\widehat{\Aux}L\cap\widehat{\Aux}M=0$.
Since $c>p(T_0)$, a summand $k(-r)$ of $\widehat P_*$ contributes
a copy of $\U L$ to $\widehat{\Aux}L$ by \eqref{ev:values}. Thus
\[
                  gL=L\qquad\text{or}\qquad \U L\cap\U(gL)=0 .
\]

Take $g$ to multiply $e_i$ by $\lambda\ne0,1$ and fix the other
generators. Then $\iota_i(gL)=\iota_iL$, so $gL=L$ unless
$\iota_iL=0$, in which case $g$ fixes $L$ pointwise. As
$(g-1)/(\lambda-1)$ projects onto the monomials containing $e_i$,
we see that $L$ is spanned by exterior monomials. If $e_I\in L$
and $g$ exchanges $i\in I$ with $j\notin I$, then $e_{I\setminus\{i\}}$
belongs to $\U L\cap\U(gL)$ by contraction, and thus $gL=L$.
By successive exchanges we obtain
$L=\bigoplus_{i\in J}V_i$ for a nonempty proper subset $J$ of the
degrees in the strand.

\subsection{Counting by exterior degree}\label{sec:degreecount}
\begin{proof}[Proof of Proposition~\ref{strict}]
For the minimizing subspace $L=\bigoplus_{i\in J}V_i$ of the preceding
subsection we have $\U L=\bigoplus_{s\in X}V_s$, where
$X=(J-1)\cup(J+3)$, omitting degrees outside $[0,n]$. Thus by
\eqref{ev:values} each permutation contributes to $\dim\widehat{\Aux}L$
the sum of the coefficients in degrees $s\in X$ of the Hilbert series
of $G(\widehat P)$. The idea is to compare each such coefficient
with the dimensions of the two possible sources in degrees $s-3$ and $s+1$.

Since the triples involve at most $51$ indices, we first omit the
common factor $(1+t)^{n-51}$ from the Hilbert series of $V^{\oplus c}$
and $G(\widehat P)$. The eight relations on a triple have degrees
$0,1,2,3$ with multiplicities $3,3,1,1$, respectively. Thus the
contribution of $G(E_h)$ is
\[
 F_h=Q^h(1+t)^{51-3h}
 \qquad\text{where}\qquad
 Q=3(1+t)^3-(1+t)(3+t^2)=2t(1+t)(3+t).
\]
Write $F=\sum_s f_st^s$ for the contribution of $G(\widehat P)$ and
set $a_i=c\binom{51}{i}$, with out-of-range coefficients zero.
The two totals on each strand are still equal. Indeed, by balance
and Lemma~\ref{ev:trunc} we have $tF\equiv c(1+t)^{51}\bmod(t^4-1)$
after multiplication by $(1+t)^{n-51}$. We may cancel this factor
at the fourth roots of unity other than $-1$, and both sides
already vanish at $-1$.

To estimate $f_s$, set $p=p(T_0)$ and write $(1+t)^3H$ for the
contribution of the summands replacing the shifted truncations.
By construction we have
\[
 (1+t)^3H=\sum_{j=16,17}m_j\sum_{h=0}^{j-1}3^{j-1-h}F_h
 \qquad\text{and}\qquad
 F=(c-p)(1+t)^{51}+\sum_{j=16,17}m_j F_j+(1+t)^3H .
\]
Since $3F_h-F_{h+1}=(3+t^2)F_h/(1+t)^2$, telescoping gives
\[
 (3+t^2)H=p(1+t)^{50}-\sum_{j=16,17}m_j F_j/(1+t)
 \qquad\text{and}\qquad
 F=c(1+t)^{51}+2(t^2-1)H .
\]
Since $h\le16$ in the sum defining $H$ and $1+t$ divides $Q$, both $H$ and each $F_j/(1+t)$ have nonnegative coefficients. Thus
$c>2p$ gives $0\le 2H\le c(1+t)^{50}/3$ coefficientwise. Setting
$b_s=c\binom{50}s$, we obtain
\[
                  a_s-b_s/3\le f_s\le a_s+b_{s-2}/3 .
\]
For $0\le s\le23$ we have $b_{s-2}<a_s/2$, while for $28\le s\le51$
we have $b_s<a_s/2$ and $b_{s-2}<a_{s-3}/2$ by symmetry and unimodality
of the $b_i$ and the equality $a_i=b_i+b_{i-1}$. Since
$a_{i+1}/a_i=(51-i)/(i+1)$, it follows that
\begin{equation}\label{ev:near}
\begin{aligned}
 a_{s-3}&<\tfrac23a_s\le f_s<\tfrac76a_s\le a_{s+1} &&(0\le s\le23),\\
 a_{s+1}&<\tfrac56a_s<f_s<a_s+\tfrac16a_{s-3}<a_{s-3} &&(28\le s\le51).
\end{aligned}
\end{equation}

Thus on each strand there is just one output degree $s_0$ for which
we have made no comparison, namely the one in $\{24,25,26,27\}$.
We can avoid this degree by using the equality of the two totals. Let $J'$ be any set of input degrees on this strand in $[0,51]$ and
set $X'=((J'-1)\cup(J'+3))\cap[0,51]$. If $s_0\notin X'$, pair each
$i\in J'$ with $i+3$ if $i<s_0$ and with $i-1$ otherwise. These are
distinct degrees in $X'$, each contributing more than $a_i$ by
\eqref{ev:near}. If $s_0\in X'$, we instead pair each omitted output
$s$ with $s+1$ if $s<s_0$ and with $s-3$ otherwise. These are distinct
omitted inputs, each contributing more than $f_s$. Subtracting from
the equal totals in the latter case, we obtain in either case
\[
                   \sum_{s\in X'}f_s\ge\sum_{i\in J'}a_i ,
\]
with equality only for the empty set and the whole strand.

To restore $(1+t)^{n-51}$, apply this inequality to
$J'=(J-d)\cap[0,51]$ with multiplicity $\binom{n-51}d$ for
$0\le d\le n-51$. We have $X'\subseteq(X-d)\cap[0,51]$. Moreover,
since $J$ is nonempty and proper, we may choose consecutive degrees
$i,i+4$ of the strand with exactly one in $J$. Taking $d=\min\{i,n-51\}$
places both in $[d,d+51]$. Thus at least one inequality is strict, giving
$\dim\widehat{\Aux}L>n!\,c\dim L$, a contradiction.
\end{proof}

\section{Completing the four maps}\label{completion}

We now return to the connecting map \eqref{ev:conn} for a balanced
pair $(T,a)$. In Section~\ref{general} the module $T$ will contain
the copy of $S$ supplying the unit of $A$, so repeating $T$ would
enlarge $A_0$. We therefore adjoin only copies of $T_*$.

We first construct an invertible matrix $J$ using an auxiliary pair. We can then adjoin equations of the form
\[
                   Jy=\epsilon_j\gamma x
\]
without imposing any restriction on $x\in V$. Here $\gamma\in\Aux$
and $\epsilon_j$ includes the $j$th copy of $W$ in the target of
$J$. On the kernel of the resulting map onto copies of $W$, the
new coordinates will allow us to prescribe the map to $G(P)$
independently in each residue class.

\begin{prop}\label{ev:complete}
For each balanced pair $(T,a)$ and $P=P(T,a)$ there is an integer
$m\ge0$ and an isomorphism
\[
          V^{\oplus(a+md_*)}\longrightarrow
                         W^{\oplus m}\oplus G(P)
\]
whose entries in the first $m$ rows belong to $\Aux$ and whose
last row has entries in $\Cols(P)$. In particular, for the enlarged
pair $(T\oplus T_*^{\oplus m},a+md_*)$ we can prescribe products
giving an invertible connecting map in \eqref{ev:conn}.
\end{prop}

\subsection{The auxiliary isomorphism}
We claim that for some positive integer $t$ there is an isomorphism
\begin{equation}\label{ev:J}
               J:V^{\oplus td_*}\longrightarrow W^{\oplus t}
                   \quad\text{with entries in }\Aux .
\end{equation}
To see the role of strict inequality in Proposition~\ref{strict},
fix $t>(\dim_k V)^2$ and write each entry of $J$ as a linear
combination of a basis of $\Aux$, taking a separate indeterminate
for each coefficient. Denote the $N$ indeterminates by
$\boldsymbol X$. Fixing $k$-bases of $V$ and $W$ and replacing
each entry of $J$ by its matrix in these bases, we obtain a square
matrix over $k[\boldsymbol X]$ of size $t\dim_k W=td_*\dim_k V$.
Denote its determinant by $\Delta(\boldsymbol X)$.

Suppose $\Delta(\boldsymbol X)=0$ and extend scalars to
$k(\boldsymbol X)$. Since $J$ preserves degree modulo four,
for some $q$ there exists a nonzero tuple
$\boldsymbol v=(v_1,\ldots,v_{td_*})\in(\V q)^{\oplus td_*}$
such that $J\boldsymbol v=0$. Set $u:=\dim\V q$,
$L:=\operatorname{span}\{v_1,\ldots,v_{td_*}\}$, and $h:=\dim L$.
After rescaling $\boldsymbol v$ we have
\[
 \operatorname{trdeg}_k k(\boldsymbol v)\le h(u-h)+td_*h-1 .
\]
Indeed, choosing $h$ coordinate projections identifying $L$ with
the coordinate space of dimension $h$, we may express the remaining
$u-h$ coordinates on $L$ in terms of these using $h(u-h)$ scalars.
The tuple is then determined by $td_*h$ further scalars, one of
which we may take to be $1$.

On the other hand, the possible values of a single row at
$\boldsymbol v$ form the space
\[
    \left\{\sum_{i=1}^{td_*}\gamma_i(v_i)\ \middle|\
             \gamma_i\in\Aux\right\}=\Aux L .
\]
As the rows involve disjoint sets of indeterminates,
$J\boldsymbol v=0$ imposes $t\dim\Aux L$ independent linear
conditions on $\boldsymbol X$ over $k(\boldsymbol v)$. Here the
rank may be computed after extending scalars to $k(\boldsymbol X)$.
Gaussian elimination over $k(\boldsymbol v)$ expresses
$t\dim\Aux L$ of the indeterminates in terms of the remaining ones.
Consequently, we have
\[
 N=\operatorname{trdeg}_k k(\boldsymbol X)
 \le h(u-h)+td_*h-1+N-t\dim\Aux L .
\]
If $h<u$, then $\dim\Aux L\ge d_*h+1$ by Proposition~\ref{strict},
contrary to $t>h(u-h)$. If $h=u$, then $\dim\Aux L=d_*u$ by
\eqref{ev:values} and balance, again a contradiction.

Thus $\Delta(\boldsymbol X)\ne0$. Since $\bar k$ is infinite,
we may choose $\boldsymbol a\in\bar k^N$ such that
$\Delta(\boldsymbol a)\ne0$. Specializing $\boldsymbol X$ to
$\boldsymbol a$ gives an isomorphism over the finite extension
$K:=k(\boldsymbol a)$ of $k$.

Let $b_1,\ldots,b_e$ be a $k$-basis of $K$. For each entry
$\gamma\in K\kk\Aux$ of the specialized map and each $1\le j\le e$,
write
\[
      b_j\gamma=\sum_{i=1}^e b_i\otimes\gamma_{ij}
      \qquad\text{with}\qquad \gamma_{ij}\in\Aux .
\]
Then for each $v\in V$ we have
\[
      \gamma(b_j\otimes v)=\sum_{i=1}^e b_i\otimes\gamma_{ij}(v).
\]
Thus, upon restriction of scalars, each $\gamma$ is represented
by the $e\times e$ matrix $(\gamma_{ij})$. This gives the desired
$k$-linear isomorphism in \eqref{ev:J} with $et$ in place of $t$.

\begin{rem}
The dimension count has a useful interpretation in terms of the
Kronecker quiver. Take two vertices and one arrow for each member
of a basis of $\Aux$, acting from $\V q$ to $W_q$. For a given
source $L$ the smallest possible target of a subrepresentation is
$\Aux L$. Thus Proposition~\ref{strict} and \eqref{ev:values}
express stability for the weight $d_*x-y$, where $x,y$ are the
two dimensions. The whole representation has weight zero and every
proper nonzero subrepresentation has negative weight.

Take a second representation with $td_*$ generators at the source
and the $t$ rows of $J$ as relations among their images under the
arrows. A map from it to the first representation is determined by
a tuple in the kernel of $J$ in degree $q$. For this vanishing of
$\Hom$ compare with Crawley-Boevey \cite[Corollary~2]{CB}. For a related
parameter count see Huizenga \cite[Section~3, proof of Proposition~3.1]{Hu},
and for images of maps into a fixed semistable representation see
Belmans et al.\ \cite[Lemma~4.1.2(a)]{BDFHMT}.
\end{rem}

\subsection{Endomorphisms obtained by solving equations}
Let $\End_0(V)$ denote the algebra of endomorphisms of $V$ preserving
exterior degree modulo four, and use $\Hom_0$ similarly. In
\eqref{ev:J} let $\epsilon_j$ denote the inclusion of the $j$th
copy of $W$ and $\pi_i$ the projection onto the $i$th copy of $V$.
For $x\in V$ and $\gamma\in\Aux$ the solution of $Jy=\epsilon_j\gamma x$
has $i$th coordinate $\pi_iJ^{-1}\epsilon_j\gamma(x)$. We now invoke
Proposition~\ref{strict} a second time.

\begin{lem}\label{ev:density}
The operators
\[
               \pi_i J^{-1}\epsilon_j\gamma \qquad \text{for} \quad\gamma\in\Aux,
\]
as $i,j$ vary, generate $\End_0(V)$ as a unital $k$-algebra.
\end{lem}
\begin{proof}
We may extend scalars to $\bar k$, since equality of the two
algebras can be checked by comparing dimensions. Let $\mathcal D$
denote the algebra generated by the indicated operators.
For any subspace $L\subseteq\V q$, we claim that
\[
    L\text{ is a }\mathcal D\text{-submodule}
    \quad\Longleftrightarrow\quad \dim\Aux L=d_*\dim L .
\]
Indeed, since the entries of $J$ belong to $\Aux$, we have
\[
             J\big(L^{\oplus td_*}\big)\subseteq(\Aux L)^{\oplus t},
\]
with equality precisely when $\dim\Aux L=d_*\dim L$, as $J$ is
invertible. Since the vectors $\epsilon_j\gamma(v)$ with $v\in L$
and $\gamma\in\Aux$ span $(\Aux L)^{\oplus t}$ as $j$ varies,
the reverse inclusion holds if and only if
$\pi_iJ^{-1}\epsilon_j\gamma(L)\subseteq L$ for all $i,j$ and
$\gamma\in\Aux$. This proves the claim. By Proposition~\ref{strict}
each $\V q$ is therefore a simple $\mathcal D$-module.

We claim that these four modules are pairwise nonisomorphic.
For $0\le q<q'\le3$, choose $I$ with $|I|=q$. Since $c>p(T_0)$,
we may fix a generator $w$ of a summand $k(-r)$ of $P_*$.
As this summand contributes $w\otimes V$ to the cokernel, for
each $\ell\notin I$ we may take $\gamma_\ell\in\Aux$ given by
$\gamma_\ell(v)=[w\otimes\iota_\ell(v)]$. Fixing $j$, we have
\[
 \bigcap_{\substack{1\le i\le td_*\\\ell\notin I}}
      \ker(\pi_iJ^{-1}\epsilon_j\gamma_\ell)
   =\bigcap_{\ell\notin I}\ker\iota_\ell
   =\operatorname{span}_{\bar k}\{e_B\mid B\subseteq I\},
\]
where the first equality follows from invertibility of $J$.
This common kernel contains $e_I$ and meets $\V{q'}$ trivially,
proving the claim.

The result now follows from the density theorem
\cite[Theorem~3.2.2(ii)]{EG}. For completeness, each
$\mathcal D$-linear endomorphism of $\V q$ is scalar by Schur's
lemma. In $\bigoplus_q(\V q)^{\oplus\dim\V q}$ consider the tuple
consisting of a basis in each degree. If it generated a proper
submodule, there would be a nonzero map to a simple quotient
annihilating the tuple. Such a quotient is isomorphic to one of
the $\V q$, and the map is a scalar linear combination of the
projections onto copies of that module. This contradicts linear
independence of its basis. Thus we can prescribe the images of
all four bases simultaneously, as desired.
\end{proof}

\begin{proof}[Proof of Proposition~\ref{ev:complete}]
We first construct a surjection onto copies of $W$ whose kernel
is parametrized by a single copy of $V$. Starting with $v\in V$,
suppose that one of the coordinates already obtained is $x=f(v)$.
For $\gamma\in\Aux$ we adjoin $td_*$ new variables $y_i\in V$
and the $t$ equations
\[
                         Jy=\epsilon_j\gamma x .
\]
Since $x$ is already a coordinate, all entries belong to $\Aux$.
Invertibility of $J$ gives $y_i=(\pi_iJ^{-1}\epsilon_j\gamma)f(v)$.

Starting with the identity on $V$, we can thus obtain any product
of the operators in Lemma~\ref{ev:density}. As $\End_0(V)$ is finite
dimensional, finitely many steps suffice for the coordinate maps
to span $\End_0(V)$.
Each step adds an invertible diagonal block $J$, so, writing $s$
for the total number of rows, we obtain an exact sequence
\[
      0\longrightarrow V\longrightarrow V^{\oplus(1+sd_*)}
          \longrightarrow W^{\oplus s}\longrightarrow0 .
\]

Taking $a$ copies of this sequence and setting $m:=as$, we obtain
a surjection $V^{\oplus(a+md_*)}\to W^{\oplus m}$ whose coordinate
maps on the kernel span $\Hom_0(V^{\oplus a},V)$. We claim that
a final row with entries in $\Cols(P)$ can induce any map in
$\Hom_0(V^{\oplus a},G(P))$ on this kernel. Indeed, for $w\in G_q(P)$
we may write $w=\sum_\ell\gamma_\ell(v_\ell)$ with
$\gamma_\ell\in\Cols(P)$ and $v_\ell\in\V q$ by \eqref{ev:values}.
For a linear functional $\xi$ on $(\V q)^{\oplus a}$ extended by
zero on the other degrees, we then have
\[
                 \xi(-)w=\sum_\ell\gamma_\ell\circ(\xi(-)v_\ell).
\]
Each map $\xi(-)v_\ell$ is a linear combination of the coordinate
maps on the kernel. Since the indicated rank-one maps span
$\Hom_0(V^{\oplus a},G(P))$, the claim follows.

By balance, $\dim_k G_q(P)=a\dim_k\V q$ for each $q$, so we may
choose the last row to induce an isomorphism on the kernel.
Appending this row gives the desired isomorphism.
\end{proof}

\section{Realizing the products in a standard graded algebra}\label{general}

In Proposition~\ref{ev:complete} we prescribed the products of the
new generators with linear forms. To obtain a standard graded
algebra, we must also realize the generators themselves as sums
of products of linear forms. The idea is to take these generators
from the socle of an auxiliary standard graded algebra $C$. Since
$C_+$ annihilates the socle, any $S$-module relations we impose
there are automatically preserved by multiplication by $C$.

\begin{proof}[Proof of Theorem~\ref{thm:level}]
\step{Choosing the generators}
Write $W':=\soc(C)$. After tensoring with $S$ and truncating in
degree $r$, each basis element of $(C/W')_h$ contributes a copy of
$S_{\le r-h}(-h)$. We will use the elements of $W'$ to supply the
generators needed to complete each of these summands.

We can fix these completions before choosing $C$. Indeed, for
each $0\le h<r$ we enlarge $S_{\le r-h}(-h)$ to a balanced pair
as in Section~\ref{sec:multiple} and apply Proposition~\ref{ev:complete}.
Let $b_0$ bound, for each of these $r$ choices, the number of
added cyclic summands $E_j$ plus the number $a$ of generators of
$Z$. All these generators have degrees between $1$ and $r-1$.
We therefore seek $C$ with socle concentrated in these degrees and
\begin{equation}\label{ev:room}
       \dim_k W'_h>b_0\dim_k(C/W')\qquad\text{for }1\le h<r .
\end{equation}

To this end, let $\mathcal P:=k[y_1,\ldots,y_N]$ with
$N>b_0\binom r2$. Since $\dim_k\mathcal P_{<h}/\dim_k\mathcal P_h=h/N$,
we can make the socle of $\mathcal P_{\le h}$ arbitrarily large
compared to its quotient by the socle. To equalize the socle
dimensions, choose a positive common multiple $m$ of the
$\dim_k\mathcal P_h$ for $1\le h<r$ and take $C$ to be the fiber
product over $k$ of $m/\dim_k\mathcal P_h$ copies of each
$\mathcal P_{\le h}$. We then have
\[
       \dim_k W'_h=m\qquad\text{and}\qquad
       \dim_k(C/W')\le\sum_{h=1}^{r-1}\frac{hm}{N}
                         =\binom r2\frac{m}{N}<\frac{m}{b_0}.
\]

\step{Realizing the modules}
Set $\widetilde S:=(S\kk C)_{\le r}$ and
$\widetilde W:=(S\kk W')_{\le r}$. Choosing a homogeneous basis
of $C/W'$ gives a graded $S$-module isomorphism
\[
 M:=\widetilde S/\widetilde W\cong
 \bigoplus_{h=0}^{r-1} S_{\le r-h}(-h)^{\oplus\dim_k(C/W')_h}.
\]
The unit of $C/W'$ gives the unique unshifted copy of $S$, which
explains why we repeated only the auxiliary summands in
Proposition~\ref{ev:complete}. Taking the direct sum of the
chosen completions gives a balanced pair $(T,a)$ with $T=M\oplus F$,
where $F$ is the sum of the added cyclic modules. With $U$, $P$,
and $Z$ as in \eqref{ev:package} and $Y:=k(-r)^{\oplus(a-p(T))}$,
we have prescribed a map
\[
           \phi\colon S_1\kk Z\longrightarrow
                    P_r=T_r\oplus U_{r-1}\oplus Y
\]
making the connecting map in \eqref{ev:conn} an isomorphism.

We summarize the notation below, writing $u$ for the linear form
we will adjoin to realize $U(-1)$.

\begin{center}
\small
\setlength{\tabcolsep}{6pt}
\renewcommand{\arraystretch}{1.12}
\begin{tabular}{@{}lcl@{}}
\toprule
Object & Possible degrees & Role\\
\midrule
$M=\widetilde S/\widetilde W$ & $0,\ldots,r$ & contains the unique unshifted copy of $S$\\
$F$ & $1,\ldots,r$ & sum of the added cyclic modules $E_j$\\
$T=M\oplus F$ & $0,\ldots,r$ & admissible module of the balanced pair $(T,a)$\\
\addlinespace
$U=T_{\le r-1}$ & $0,\ldots,r-1$ & gives the summand $uU\cong U(-1)$ of $P$\\
$Z=k(-(r-1))^{\oplus a}$ & $r-1$ & generators whose products with $S_1$ we prescribe\\
$Y=k(-r)^{\oplus(a-p(T))}$ & $r$ & completes $T_r$ to a copy of $Z(-1)$\\
\addlinespace
$\widehat T$ & $0,\ldots,r$ & keeps the products of $S_1$ with $Z$ independent\\
$A$ & $0,\ldots,r$ & realizes the prescribed extension of $Z$ by $P$\\
$I=(u)+A_r$ & $1,\ldots,r$ & isomorphic to $(U\oplus Z)(-1)$ as an $A$-module\\
$L=A/I$ & $0,\ldots,r-1$ & quotient with $Z\subseteq\soc(L)$ and $L/Z\cong U$\\
\bottomrule
\end{tabular}
\end{center}

To keep the products of $S_1$ with $Z$ independent, we retain a
copy of $S_{\le1}$ for each generator of $Z$. More precisely, we
claim that there is a graded $S$-module surjection
\[
       \psi\colon\widetilde W\twoheadrightarrow F\oplus(S_{\le1}\kk Z).
\]
Indeed, each basis element of $W'_h$ supplies a copy of
$S_{\le r-h}(-h)$ whose generator can be sent to any element of
degree $h$ since the target vanishes above degree $r$. As at most
$b_0\dim_k(C/W')$ generators are needed, \eqref{ev:room} suffices
in every degree.

Since $C_+\widetilde W=0$, the kernel of $\psi$ is an ideal of
$\widetilde S$. Choosing a graded vector space complement to $W'$
in $C$ gives an isomorphism of graded $S$-modules
\[
          \widehat T:=\widetilde S/\ker\psi\cong T\oplus(S_{\le1}\kk Z).
\]
The last summand is an ideal since $C_+$ annihilates it, and we give
$T$ the algebra structure of the quotient by this ideal, and note the
$S$-linear section $T\to\widehat T$ need not be multiplicative.

\step{Realizing the products}
To obtain the summand $U(-1)$ in \eqref{ev:package}, we adjoin a
linear form $u$ and set
\[
                B':=\big(\widehat T[u]/(u^2,uZ)\big)_{\le r}.
\]
Indeed, in $\widehat T[u]/(u^2,uZ)$ the coefficient of $u$ is
determined modulo the ideal $(Z)=S_{\le1}\kk Z$ of $\widehat T$.
Since $\widehat T/(Z)=T$ and $u$ has degree one, truncating in
degree $r$ gives an isomorphism of graded $\widehat T$-modules
\[
       \widehat T\oplus U(-1)\xrightarrow{\ \cong\ } B'
       \qquad\text{given by}\qquad (x,\bar y)\longmapsto x+uy ,
\]
where $\bar y$ denotes the image of $y\in\widehat T$ in
$U=T_{\le r-1}$. In particular, we have $(u)=uU\cong U(-1)$. Identifying $U_{r-1}$ with $uU_{r-1}$, we may
now prescribe the products of $S_1$ with $Z$ by considering the map
\[
 \begin{aligned}
     B'_r=T_r\oplus uU_{r-1}\oplus(S_1\kk Z)
                          &\longrightarrow T_r\oplus uU_{r-1}\oplus Y,\\
                    (x,w,v)&\longmapsto(x,w,0)+\phi(v).
 \end{aligned}
\]
Since $Y\kk V$ is a direct summand of $G(P)$, surjectivity of
$\Theta$ forces the projection of $\phi$ onto $Y$ to be surjective.
Thus the displayed map is onto, and its kernel is an ideal of $B'$
since it lies in degree $r$. Let $A$ denote the quotient by this ideal.

As a quotient of $B'$, the algebra $A$ is standard graded.
Moreover, $S$ embeds in $A$ since $\widetilde W\cap S=0$ and
the last map is the identity on $T_r$. Thus the $x_i,z_I$ remain
linearly independent and $b$ remains a cycle. As an $S$-module,
$A$ is precisely the extension $P'$ of Section~\ref{sec:prod},
since $sw=\phi(s\otimes w)$ in $A$ for $s\in S_1$ and $w\in Z$.
This establishes \textup{(A2)} by the choice of $\phi$. Finally, we have
\[
       \soc(A)\kk V\subseteq\ker D=\im D\subseteq P\kk V ,
\]
so $\soc(A)\subseteq\soc_S(P)=P_r=A_r$, and as $A_r\subseteq\soc(A)$,
this proves \textup{(A1)}.

\step{The homology estimate}
Set $I:=(u)+A_r$ and $L:=A/I$. Since the kernel of $B'\to A$
is concentrated in degree $r$, we have
$L\cong(B'/(u))_{\le r-1}\cong\widehat T_{\le r-1}$.
In particular, the map $Z\to L$ is injective, and identifying $Z$
with its image, we have
\[
       Z\subseteq L_{r-1}\subseteq\soc(L)
       \qquad\text{and}\qquad L/Z\cong T_{\le r-1}=U .
\]
Moreover, the kernel of $B'\to A$ meets $uU_{r-1}$ trivially,
so the quotient map is injective on $uU$. Thus multiplication
by $u$ induces an isomorphism of graded $A$-modules
\[
       (L/Z)(-1)\xrightarrow{\ \cong\ }(u)
       \qquad\text{given by}\qquad \bar v\longmapsto uv .
\]
Since $T_r\oplus Y$ has dimension $a$ and is killed by $A_+$,
we obtain an isomorphism of graded $A$-modules
\[
         I=uU\oplus T_r\oplus Y\ \cong\ (U\oplus Z)(-1).
\]

Let $X$ be a nonnegative minimal complex of finitely generated free
$A$-modules. Ignoring internal gradings, for each finitely generated
$A$-module $N$ we set
\[
     N^\vee:=\Hom_k(N,k)\qquad\text{and}\qquad
     h_i(N):=\dim_k\HH_i(N^\vee\otimes_A X).
\]
Dualizing the short exact sequences associated to $Z\subseteq L$
and $I\subseteq A$ and tensoring with $X$, we obtain
\[
   h_i(L)\le h_i(U)+h_i(Z)=h_i(I)
   \qquad\text{and}\qquad h_i(I)\le h_i(A)+h_{i-1}(L).
\]
Thus $h_i(A)\ge h_i(I)-h_{i-1}(I)$. Since $h_{-1}(I)=0$, summing across these gives
\[
       \sum_{i=0}^j h_i(A)\ge h_j(I)\ge h_j(Z)=a\rank_A(X_j),
\]
where the equality follows from minimality of $X$ and since $A_+Z=0$ in $L$.
As $a\ge1$, this proves \textup{(A3)}, completing the proof of
Theorem~\ref{thm:level} and hence the construction used in
Theorems~\ref{thm:negative} and~\ref{thm:betti}.
\end{proof}

\begingroup\small
\section*{Acknowledgments}

We are grateful to Michael Brown and Mark Walker for helpful discussions on support theory for derived complete intersections, which served as a key starting point for the construction of Theorem~\ref{thm:negative}. 

\section*{AI Use Disclosure}
Various AI models were used to explore proof strategies, check
calculations, locate references, and revise the exposition. In
particular, they assisted in the construction of the coefficient algebra in
Sections~\ref{linear}--\ref{general}, including the choice of
multiplicities in \eqref{ev:T0}, the Hilbert series argument in
the proof of Proposition~\ref{strict}, and the use of the density
theorem in completing the last differential.
They also suggested the external tensor power argument in
Corollary~\ref{cor:drops}.  We thank OpenAI for providing complimentary workspace and model access through the ChatGPT for Academic Researchers program, which supported this work. The author takes full responsibility for all content.

\endgroup

\end{document}